\documentclass[12pt]{amsart}

\usepackage{amsfonts,amsthm,amsmath,amssymb,amscd,mathrsfs,tikz}
\usepackage{graphics}
\usepackage{indentfirst}
\usepackage{cite}
\usepackage{comment}
\usepackage{latexsym}
\usepackage[dvips]{epsfig}

\usepackage{color}

\usepackage{hyperref}

\newtheorem{theorem}{Theorem}[section]
\newtheorem{remark}{Remark}[section]

\newtheorem{lemma}[theorem]{Lemma}
\newtheorem{prop}[theorem]{Proposition}

\newcommand{\R}{\mathbb{R}}

\def\dd{\mathop{}\!\mathrm{d}}

\begin{document}

\title[Rigidity of Hagen--Poiseuille flows]{Rigidity of Hagen--Poiseuille flows in a straight pipe} 

\author{Kaijian Sha}
\address{School of Mathematical Sciences, Eastern Institute of Technology, Ningbo, China}
\email{kjsha11@outlook.com}

\author{Yun Wang}
\address{School of Mathematical Sciences, Center for dynamical systems and differential equations, Soochow University, Suzhou, China}
\email{ywang3@suda.edu.cn}

\author{Chunjing Xie}
\address{School of Mathematical Sciences, 
Ministry of Education Key Laboratory of Scientific and Engineering Computing,
and CMA-Shanghai, Shanghai Jiao Tong University, 800 Dongchuan Road, Shanghai, China}
\email{cjxie@sjtu.edu.cn}

\begin{abstract} 
For a smooth axisymmetric solution of the stationary incompressible Navier--Stokes equations in an infinite straight circular pipe with no-slip boundary conditions, we prove that it must be the Hagen--Poiseuille flow if it is uniformly bounded and has nonnegative axial velocity. No smallness assumption on the flux or on the velocity is required. 
First, this flow is shown to have zero swirl via a maximum principle and compactness argument. Second, using a square-root transformation of the stream function and a suitable multiplier for the normalized azimuthal vorticity equation, we derive a transformed identity characterizing the deviation of the solution from the Hagen--Poiseuille flow. 
\end{abstract}



\maketitle 

\section{Introduction and main results}
The mathematical study of the stationary incompressible Navier--Stokes equations
\begin{equation}\label{NS}
\begin{cases}
-\Delta u+u\cdot\nabla u+\nabla p=0,\\
\nabla\cdot u=0,
\end{cases} 
\end{equation}
in $\Omega \subset \mathbb{R}^n(n=2,3)$, supplemented with suitable boundary conditions, goes back to the pioneering work of Leray \cite{Leray1933}; see also \cite{Galdi2011}. The unknown functions $u$ and $p$ in \eqref{NS} are the velocity field and pressure, respectively. When $\Omega$ is bounded, the existence of solutions has been extensively studied since Leray \cite{Leray1933}. In particular, Korobkov, Pileckas and Russo \cite{KorobkovPileckasRusso2015} established the existence of solutions in general two-dimensional bounded domains and three-dimensional axially symmetric bounded domains. However, uniqueness remains a challenging issue, especially for solutions with large data.

When $\Omega$ is an infinitely long nozzle tending to straight at far ends, the problem on the existence of solutions satisfying the no-slip boundary condition 
and prescribed fluxes, with the additional requirement that the solutions approach the corresponding shear flows at infinity, is called \textit{Leray's problem} nowadays (\hspace{1sp}\cite{Galdi2011}). In particular, if $\Omega$ coincides with the straight pipe 
\[\{(x,y,z):~r=\sqrt{x^2+y^2}<1,~z\in \R\}\]
at far fields, the corresponding asymptotic profile is given by the classical Hagen--Poiseuille flow 
\[
U_0 =\frac{2\Phi}{\pi}(1-r^2)e_z, \quad P_0=-\frac{8\Phi}{\pi}z+p_0,
\]
which is determined uniquely by the no-slip boundary condition and the prescribed flux $\Phi\in \R$.

The significant progress on Leray's problem by Amick \cite{Amick1977,AmickFraenkel1980} and Ladyzhenskaya and Solonnikov \cite{LadyzhenskayaSolonnikov1980} established the existence and uniqueness of solutions when the fluxes are sufficiently small. In particular, Ladyzhenskaya and Solonnikov~\cite{LadyzhenskayaSolonnikov1980} proved the existence of solutions with infinite Dirichlet energy for arbitrary fluxes. However, the convergence of such solutions to Hagen--Poiseuille flows at infinity remains a challenging issue in general. The major task to resolve Leray's problem is therefore to identify the possible limits of a solution at each far end.  

An important observation is that the solutions constructed by Ladyzhenskaya and Solonnikov are uniformly bounded in the local $H^1$ norm. This uniform bound, together with local compactness and the blow-up arguments, allows one to extract subsequential limits of the solutions at infinity. Consequently, identifying these limits as Hagen--Poiseuille flows reduces to establishing a Liouville-type theorem, namely, the global uniqueness of Hagen--Poiseuille flows in a straight pipe within an appropriate class of solutions, one may refer to \cite{WangXie2022} for the detailed explanations.

The uniqueness of Poiseuille flows is a highly nontrivial problem, particularly when the flux is large, since the standard energy argument for the perturbation around Hagen--Poiseuille flows involves a term proportional to the flux. Important progress has been made in recent years on the local uniqueness and structural stability of Hagen--Poiseuille flows. In three-dimensional circular pipes, Wang and Xie~\cite{WangXie2022} proved uniform nonlinear structural stability of the Hagen--Poiseuille flow for axisymmetric perturbations with arbitrary flux. They also obtained existence and far-field asymptotic results for large axisymmetric solutions satisfying suitable perturbative assumptions~\cite{WangXie2022Large}. Related structural stability results under Navier slip boundary conditions were established in~\cite{WangXie2023}. 

For two-dimensional channels, Rabier~\cite{Rabier2002Symmetric,Rabier2002Nonsymmetric} investigated the invertibility of the linearized stationary Navier--Stokes operator around Poiseuille flows. Sha, Wang and Xie~\cite{ShaWangXie2023,ShaWangXie2024} established uniform structural stability and conditional uniqueness results for Poiseuille flows in two-dimensional periodic strips, including the large-flux regime. The proofs rely on refined estimates for the linearized equations and a careful analysis of the boundary layers. More recently, Galdi, Gazzola, Korobkov, Ren and Sperone \cite{GaldiGazzolaKorobkovRenSperone2026} proved the local uniqueness and nonlinear structural stability of Couette--Poiseuille flows in a two-dimensional infinite channel for arbitrary values of the flux.

{There are quite a few studies on the  Liouville-type theorems for the stationary Navier--Stokes equations in the recent years.  
An important progress is due to  Koch, Nadirashvili, Seregin and \v{S}ver\'ak \cite{KNSS2009}. They established  Liouville type resutls for bounded ancient solutions  in two dimensions and in the three-dimensional axisymmetric setting without swirl. Their results imply, in particular, that bounded stationary solutions in these classes are constant.  One may also refer to \cite{CSTY2008} for the analysis for the ancient solutions of Navier-Stokes equations.  Later, it was showed in  \cite{LeiRenZhang} that bounded axisymmetric ancient and thus steady solutions of Navier-Stokes equations, which are periodic in the axial direction and satisfy certain decay for the swirl velocity, must be trivial.  For flows in domains with boundaries, it was proved by Carrillo, Pan, Zhang and Zhao \cite{CarrilloPanZhangZhao2020} that smooth bounded stationary solutions with finite Dirichlet integral in a three-dimensional slab and homogeneous Dirichlet boundary conditions must vanish. Bang, Gui, Wang and Xie \cite{BangGuiWangXie2025} established Liouville-type theorems in the three-dimensional slab, including the characterization of Poiseuille flows under a smallness condition on the velocity. The rigidity results for Taylor--Couette--Poiseuille flows between two rotating concentric cylinders under suitable smallness assumptions were obtained by  Kozono, Terasawa and Wakasugi \cite{KozonoTerasawaWakasugi2024}. For further Liouville-type results for stationary Navier--Stokes equations under various integrability or decay assumptions, we refer to \cite{CarrilloPanZhang2020,ChaeWolf2016,KozonoTerasawaWakasugi2017,Tsai2021,Wang2019, HanWangXie} and the references therein.
}

Despite these advances, the global uniqueness of Hagen--Poiseuille flows in three-dimensional pipes remains largely open. In particular, it is not known whether the prescribed flux and uniformly bounded local $H^1$ norm alone are sufficient to characterize the Hagen--Poiseuille flow, even within the class of axisymmetric solutions. The purpose of the present paper is to establish such a rigidity property for axisymmetric steady flows in a straight circular pipe, when the axial velocity does not change sign. More precisely, we consider the Navier--Stokes system \eqref{NS} in the
infinitely long straight pipe $\Omega=B_1(0)\times\mathbb R\subset\mathbb R^3$, where \(B_1(0)\subset\mathbb R^2\) is the unit disk. The system \eqref{NS} is supplemented with the no-slip boundary condition
\begin{equation}\label{BC}
u=0\qquad\text{on }\partial\Omega,
\end{equation}
and the prescribed flux condition
\begin{equation}\label{flux}
\Phi:=\int_{B_1(0)}u^z(x,y,z)\dd x\dd y,
\end{equation}
where $\Phi\in\mathbb R$ is a given constant. Our main result is the following.

\begin{theorem}\label{thm:main}
Suppose that $(u,p)$ is a smooth axisymmetric solution of \eqref{NS}--\eqref{flux} satisfying the uniform bound
\begin{equation}\label{eq:uniform_bound_u}
\|u\|_{L^\infty( \Omega )} <\infty.
\end{equation}
If $u^z\geq0$ in $\Omega$, then $u$ is necessarily the Hagen--Poiseuille flow with the same axial flux. More precisely,
\begin{equation}\label{eq:main-conclusion}
u(r,z)=\frac{2\Phi}{\pi}(1-r^2)e_z,
\qquad
p(r,z)=-\frac{8\Phi}{\pi}z+p_0.
\end{equation}
\end{theorem}

There are a few remarks in order.
\begin{remark}
The analogous conclusion holds if $u^z\leq0$ in $\Omega$.
\end{remark}
\begin{remark}
The assumption $u^z\geq0$ means that the flow has no reversal in the axial direction. In particular, no smallness condition on the flux or the velocity is imposed. Hence Theorem \ref{thm:main} is really a global rigidity in the axisymmetric class. 
\end{remark}  
\begin{remark}
The uniform bound \eqref{eq:uniform_bound_u} is automatically satisfied by solutions with uniformly bounded local $H^1$ norms, namely, those satisfying
\[
\sup_{z_0\in\mathbb R}
\|u\|_{H^1(B_1\times(z_0-1,z_0+1))}<\infty.
\]
Indeed, since the boundary of the pipe is smooth, the assertion follows from standard Stokes regularity estimates and a bootstrap argument. 

\end{remark} 

We briefly explain the main ideas of the proof. The first step is to show that the swirl component vanishes. For axisymmetric solutions, the angular momentum $ru^\theta$ satisfies a scalar elliptic equation to which the strong maximum principle can be applied (see also \cite{CSTY2008,KNSS2009,Tsai2018}). Combining the uniform regularity with a compactness argument, we obtain $u^\theta\equiv0$. The resulting swirl-free velocity admits a stream function $\Psi$ satisfying
\[
u^r=-\frac{\partial_z\Psi}{r},
\qquad
u^z=\frac{\partial_r\Psi}{r},
\qquad
\Psi(0,z)=0,
\qquad
\Psi(1,z)=Q:=\frac{\Phi}{2\pi}.
\]
The rigidity in the case $\Phi=0$ follows directly from $u^z\geq0$ and incompressibility, so it remains to consider the case $\Phi>0$. The key point is to exploit the nonnegativity of $u^z$ through a square-root transformation of the stream function. Formally, we introduce
\[
H(r,z)=\sqrt{1-\frac{\Psi(r,z)}{Q}},
\qquad
b(s,z)=-\partial_s H(\sqrt{s},z)\quad \text{ and }\quad s=r^2.
\]
For the Hagen--Poiseuille flow, $H(r,z)=1-r^2$ and $b\equiv1$. The nonnegativity of $u^z$ implies that $b\geq0$ wherever  $H$ is smooth up to the boundary, while the flux constraint gives $\int_0^1 b(s,z) \dd s=1$. Hence the rigidity reduces to showing that $b=1$. For flows periodic in the axial direction, we test the following equation for $\xi = \frac{1}{r}(\partial_z u^r -\partial_r u^z)$, 
\[\left(\partial_{rr}+\frac3r\partial_r+\partial_{zz}\right)\xi
=u^r\partial_r\xi+u^z\partial_z\xi,
\]
by the multiplier $H-h$, where $h(r,z)=1-r^2$. Then the nonnegativity of $b$ allows us to conclude that $b\equiv1$ for flows periodic in the axial direction.

There are two additional difficulties in extending this argument to the general case. First, the transformed function $H$ need not be smooth up to the boundary. Second, the integrals over the infinite pipe need not be finite.  To address the first issue, we introduce a regularized velocity $u_\varepsilon=u+\varepsilon U$ by adding a small auxiliary Hagen--Poiseuille flow to the velocity. Then its modified profile $H_\varepsilon$ is smooth up to the boundary and the corresponding normalized vorticity $\xi_\varepsilon$ satisfies
\[
\left(\partial_{rr}+\frac3r\partial_r+\partial_{zz}\right)\xi_\varepsilon
=u_\varepsilon^r\partial_r\xi_\varepsilon
+u_\varepsilon^z\partial_z\xi_\varepsilon
-4\varepsilon Qh\,\partial_z\xi.
\]
Moreover, for the infinite pipe, we choose an axial cutoff function $\chi_R(z)$, which is equal to one on $[-R,R]$ and supported in $[-2R,2R]$. Then testing the normalized vorticity equation for $\xi_\varepsilon$ by the multiplier with axial cutoff.

The rest of the paper is organized as follows. In Section~\ref{sec:vanishing_swirl}, we prove that the swirl velocity of bounded solutions must vanish. Section~\ref{sec:kinematic-identity} develops the square-root stream-function formulation and establishes rigidity in the periodic case under the additional smoothness assumption on the square-root profile. In Section~\ref{sec:regularization}, we introduce the auxiliary Poiseuille regularization and derive estimates uniform in the regularization parameter. Section~\ref{sec:axial-cutoff} establishes the axial cutoff estimate and completes the proof of Theorem~\ref{thm:main}.

\section{Vanishing of swirl velocity}\label{sec:vanishing_swirl}
The first step in the proof of Theorem \ref{thm:main} is to show that the swirl component of the velocity vanishes. This is a consequence of the strong maximum principle applied to the angular momentum equation, together with uniform regularity estimates for the velocity under axial translations.

The following lemma establishes uniform pointwise estimates of the derivatives of the velocity. 
\begin{lemma} \label{lem:uniform_u}
    Suppose that $(u,p)$ is a smooth solution of the  Navier-Stokes system \eqref{NS}-\eqref{BC} and
satisfies the uniform bound \eqref{eq:uniform_bound_u}. Then, for any $k\in \mathbb{N}$, there exists a constant $C_k$ such that
\begin{equation}\label{eq:uniform_Du}
    \sup_{x\in \Omega}|\nabla^k u(x)|\le C_k.
\end{equation} 
\end{lemma}
The proof is based on the uniform bound \eqref{eq:uniform_bound_u} and the interior and lateral-boundary Stokes estimates (see, for example, \cite{Galdi2011}), together with a bootstrap argument. It is standard, so the details are omitted here.

For the axisymmetric velocity field
\[u=u^re_r+u^\theta e_\theta+u^ze_z,\]
we write also $u=u(r,z)$ in the cylindrical coordinates. Then according to \cite{LiuWang2009}, the smoothness of $u$ implies that  $u(r,z)\in C^\infty([0,1]\times\R)$ with 
\[ u^r(1,z)= u^\theta(1,z)= u^z(1,z)=0 \]
and 
\[ \partial_r^{2k}u^r(0,z)=\partial_r^{2k}u^\theta(0,z) =\partial_r^{2k+1}u^z(0,z)=0,\quad \text{ for }k=0,1,2,\cdots\]

In the cylindrical coordinates, the azimuthal component of the Navier-Stokes system \eqref{NS} is
\begin{equation}\label{eq:theta-swirl}
-\left(\partial_{rr}+\frac1r\partial_r+\partial_{zz}
-\frac1{r^2}\right)u^\theta
+u^r\partial_r u^\theta+u^z\partial_z u^\theta
+\frac{u^r}{r}u^\theta=0.
\end{equation}
Define the angular momentum
\[
\Gamma(r,z):=r u^\theta(r,z).
\]
The straightforward computations yield
\begin{equation}\label{eq:Gamma-swirl}
\left(\Gamma_{rr}-\frac1r\Gamma_r+\Gamma_{zz}\right)
-u^r\Gamma_r-u^z\Gamma_z=0,
\qquad 0<r<1,\ z\in\mathbb R.
\end{equation}
In particular, this is a linear second-order elliptic equation for $\Gamma$ without a zeroth-order term. Then we have the following result on the vanishing of swirl component of the velocity.

\begin{prop}\label{prop_vanishingswirl}
  Suppose that $(u,p)$ is a smooth axisymmetric solution of the Navier-Stokes system \eqref{NS}-\eqref{BC} and satisfies the uniform bound \eqref{eq:uniform_bound_u}. Then  
\[
u^\theta\equiv0\qquad\text{in }\Omega.
\] 
\end{prop}
\begin{proof} 
    In the cylindrical coordinates, we have
\begin{equation}\label{eq:axisymmetric-gradient}
\begin{aligned}
|\nabla u|^2
= |\partial_r u^r|^2+|\partial_z u^r|^2
+|\partial_r u^\theta|^2+|\partial_z u^\theta|^2 +|\partial_r u^z|^2+|\partial_z u^z|^2
+\frac{|u^r|^2+|u^\theta|^2}{r^2}.
\end{aligned}
\end{equation}
This, together with the uniform bound \eqref{eq:uniform_Du}, gives
\[
|u^\theta(r,z)| \leq Cr |\nabla u|\le Cr,
\qquad |\Gamma(r,z)|\le Cr^2.
\]
At the lateral wall, $u^\theta(1,z)=0$. Moreover, integrating the radial derivative $\partial_r u^\theta$ along a ray and using the uniform bound \eqref{eq:uniform_Du} give 
\[
|u^\theta(r,z)|\le \left|\int_{r}^1 \partial_r u^\theta \dd r\right| \leq C(1-r) \]
and
\[ |\Gamma(r,z)|\le Cr(1-r).
\]
Consequently,
\begin{equation}\label{eq:boundary-decay-swirl}
|\Gamma(r,z)|\le C\min\{r^2, 1-r \},
\qquad \text{ for any }0\le r\le1,\ z\in\mathbb R.
\end{equation}
In particular, $\Gamma$  satisfies
\(
\Gamma(0,z)=\Gamma(1,z)=0.
\) \, 
Set
\[
m:=\sup_{(r,z)\in(0,1)\times\mathbb R}\Gamma(r,z).
\]
Suppose for contradiction that $m>0$. Choose $(r_n,z_n)$ such that
\begin{equation}\label{eq:max-sequence-swirl}
\Gamma(r_n,z_n)\to m.
\end{equation}
In particular, $\Gamma(r_n,z_n)\ge \frac{m}{2}$ for sufficiently large $n$. By \eqref{eq:boundary-decay-swirl}, it holds that
\[ \frac{m}{2} \leq \Gamma(r_n,z_n) \leq C\min\{r_n^2, 1-r_n \}. \]
Thus,
\[ r_n^2 \ge \frac{m}{2C},\qquad 1-r_n\ge \frac{m}{2C}.\]
Then there exists $\delta\in(0,\frac12)$ such that for all sufficiently large $n$,
\[
\delta\le r_n\le1-\delta.
\]
Passing to a subsequence, we have $r_n\to r_*\in[\delta,1-\delta]$.

Define the axial translates
\[
u_n(r,z):=u(r,z+z_n),
\qquad \Gamma_n(r,z):=\Gamma(r,z+z_n).
\]
Then 
\[ \Gamma_n(r_n,0)\to m.\]
By the uniform bound \eqref{eq:uniform_Du} and the Arzel\`a--Ascoli theorem, there exists a diagonal subsequence satisfying
\[
u_n\to u_\infty
\quad\text{in }C^2_{\mathrm{loc}}(\overline\Omega).
\]
Consequently,  
\[
\Gamma_n\to \Gamma_\infty
\quad\text{in }C^2_{\mathrm{loc}}([0,1]\times\mathbb R).
\]
Since $\Gamma_n\le m$ everywhere, we have $\Gamma_\infty\le m$. The limit satisfies
\begin{equation}\label{eq:Gamma-limit-swirl}
\left((\Gamma_\infty)_{rr}-\frac1r(\Gamma_\infty)_r
+(\Gamma_\infty)_{zz}\right)
-u_\infty^r(\Gamma_\infty)_r
-u_\infty^z(\Gamma_\infty)_z=0
\end{equation}
in $(0,1)\times\mathbb R$, and
$\Gamma_\infty(1,z)=0$ for every $z$. 
Moreover, \eqref{eq:max-sequence-swirl} implies 
\[
\Gamma_\infty(r_*,0)
=\lim_{n\to\infty}\Gamma_n(r_n,0)=m.
\]
Thus $\Gamma_\infty$ attains its global maximum at the interior
point $(r_*,0)$.

On every compact subset of $(0,1)\times\mathbb R$, the coefficients of \eqref{eq:Gamma-limit-swirl} are bounded and its principal part is uniformly elliptic. The singular coefficient $-\frac1r$ causes no problem because the axis is excluded. Since the domain is connected
and there is no zeroth-order term, the strong maximum principle implies
\[
\Gamma_\infty\equiv m
\qquad\text{in }(0,1)\times\mathbb R.
\]
By continuity up to $r=1$ and the no-slip condition, one has
\[
m=\Gamma_\infty(1,z)=0.
\]
This leads to a contradiction, and hence, $\sup\Gamma\le0$.

Finally, $-\Gamma$ satisfies the same linear equation
\eqref{eq:Gamma-swirl} and the same boundary estimates. Repeating
the preceding argument for $-\Gamma$ gives
$\sup(-\Gamma)\le0$, or equivalently $\inf\Gamma\ge0$.
Therefore $\Gamma\equiv0$. Since $\Gamma=ru^\theta$ for $r>0$, 
and $u$ is continuous at the axis, we conclude that
\[
u^\theta\equiv0\quad\text{in }\Omega.
\]
Then we finish the proof of this proposition.
\end{proof}

\section{The periodic solution with smooth square-root stream-function}
\label{sec:kinematic-identity}
In this section, we illustrate the main ideas of the proof of Theorem \ref{thm:main} by considering the special case in which $u$ is periodic in the axial variable, $u^z\ge0$, and the smoothness assumption \eqref{smooth_widehatH} holds. We introduce a square-root transformation of the stream function and derive a weighted energy estimate for the normalized vorticity equation, which yields the rigidity of Hagen--Poiseuille flows in this setting. The proof of Theorem~\ref{thm:main} follows the same strategy, with additional arguments to handle the possible singularity of the square-root profile and the lack of axial periodicity.

By the preceding section, we have already established that $u^\theta=0$. Thus
\[
u=u^r(r,z)e_r+u^z(r,z)e_z.
\]
Since the axial flux is independent of $z$, i.e. 
\[
\Phi=2\pi\int_0^1 u^z(r,z)r\dd r,
\]
if $\Phi=0$, the assumption $u^z\ge0$ implies $u^z\equiv0$. The incompressibility condition becomes $\partial_r(ru^r)=0$. This, together with the boundary condition $u^r(1,z)=0$, shows that $u^r\equiv0$. Thus the zero-flux case is trivial, and we assume in the rest of this paper that
\[
u^z(r,z)\ge 0,
\qquad
Q:=\frac{\Phi}{2\pi}>0.
\]
 

Define the stream function 
\[\Psi (r,z)=\int_0^r tu^z(t,z)\dd t,\] 
such that
\begin{equation}\label{eq:kin-velocity}
u^r=-\frac{\partial_z\Psi }{r} \qquad \text{ and } \qquad 
u^z=\frac{\partial_r\Psi }{r}.
\end{equation}
Then the flux constraint \eqref{flux} and no-slip boundary condition \eqref{BC} give 
\[
\Psi(0,z)=0,\qquad \Psi(1,z)= Q \quad\text{ and }\quad\partial_r\Psi(1,z)=0.
\]

Next, we introduce the differential operators
\begin{equation}\label{eq:kin-operators}
\mathcal L
=\partial_{rr}-\frac1r\partial_r+\partial_{zz},
\qquad
\mathcal D
=\partial_{rr}+\frac3r\partial_r+\partial_{zz},
\end{equation} 
Then the normalized azimuthal vorticity is 
\begin{equation}\label{def:azimuthalv}
\xi :=\frac{\partial_z u^r-\partial_r u^z}{r}=-\frac{\mathcal L\Psi}{r^2}.
\end{equation}
Straightforward calculations show that $\xi$ satisfies the equation
\begin{equation}\label{eq:kin-xi-equation}
\mathcal D\xi
=u^r\partial_r\xi+u^z\partial_z\xi.
\end{equation}

For the Hagen--Poiseuille flow with flux $\Phi= 2\pi Q$, the velocity field and stream function are given by 
\[
U_0=4Q(1-r^2)e_z,\qquad
\Psi_0=Q\bigl[1-(1-r^2)^2\bigr].
\]
Writing $h(r):=1-r^2$, we have $\mathcal Lh=0$ and 
\begin{equation}\label{eq:kin-Lh}
\Psi_0=Q(1-h^2). 
\end{equation}
We therefore set
\begin{equation}\label{eq:kin-H-definition}
H(r,z):=\sqrt{1-\frac{\Psi(r,z)}Q}
=\left(\frac1Q\int_r^1t\,u^z(t,z)\dd t\right)^{\frac12}.
\end{equation}
Since $u^z\ge 0$, one has $0\leq \Psi (r,z)\leq Q$, and hence $0\leq H \leq 1$. Since $\Psi$ is axisymmetric, so is $H$. It also  follows that
\begin{equation}\label{eq:kin-H-assumptions-1}
H(0,z)=1,\qquad H(1,z)=0.
\end{equation}

Now we consider the special case that $u$ is periodic.
\begin{prop} 
\label{prop:periodic-rigidity}
Let $(u,p)$ be a smooth axisymmetric solution of the steady Navier--Stokes system \eqref{NS}-\eqref{flux}. Suppose that $u$ is periodic in the axial variable $z$ with period $\ell>0$, $u^z\ge 0$, and 
\begin{equation}\label{smooth_widehatH}
\widehat H(s,z):=H(\sqrt{s},z)
\in C^\infty\left([0,1]\times \mathbb R \right).
\end{equation}
Then $(u,p)$ is the Hagen--Poiseuille flow:
\begin{equation}\label{eq:periodic-Poiseuille} 
u(r,z)=4Q(1-r^2)e_z,
\qquad
p(r,z)=-16 Qz+p_0, 
\end{equation}
where $Q=\frac{\Phi}{2\pi}$.
\end{prop}
\begin{proof}
The proof is divided into five steps.

\medskip\noindent
\textbf{Step 1. Testing the vorticity equation.} The smoothness assumption on $\widehat H$ implies that
$H(r,z)=\widehat H(r^2,z)$ is smooth up to the wall and across
the axis. Moreover, since $\widehat H(0,z) =H(0,z)=1$, we have 
\[
\begin{aligned}
\frac{H(r,z)-h(r)}{r^2}
=&~\frac{\widehat H(r^2,z)-\widehat H(0,z)+r^2}{r^2}
=~1+ \int_0^1 \partial_s \widehat H (tr^2,z)\dd t.
\end{aligned}
\] 
Thus the quotient extends smoothly across $r=0$. In particular, its radial derivative is $O(r)$ near the axis, since $\partial_{ss}\widehat{H}$ is uniformly bounded. These properties justify the integrations by parts below.

Multiplying \eqref{eq:kin-xi-equation} by $H-h$ and integrating the resulting equation with respect to the measure $r\dd r\dd z$ over $D_\ell=(0,1)\times(0,\ell)$, we obtain
\begin{equation}\label{eq:kin-tested-balance}
\int_{D_\ell} \mathcal D\xi (H-h)r\dd r\dd z
=
\int_{D_\ell} (u\cdot\nabla\xi) (H-h)r\dd r\dd z.
\end{equation}

\medskip\noindent
\textbf{Step 2. The convection term.} 
Since $\Psi=Q(1-H^2)$, it follows from the stream-function
representation that
\[
u^r=\frac{2QH}{r}\partial_z H,
\qquad
u^z=-\frac{2QH}{r}\partial_r H,\qquad \text{ for }r>0.
\]
Then 
\[u\cdot \nabla H = u^r\partial_r H + u^z\partial_z H = 0.\]
The identity also extends to the axis by smoothness. Moreover, recalling $h(r)=1  -r^2$, we have 
\[u\cdot\nabla(H-h)=-u\cdot\nabla h=2ru^r.\]
With this formula, we apply integration by parts to obtain 
\begin{equation}\nonumber
\begin{aligned}
 \int_{D_\ell}
 (u\cdot\nabla\xi)(H-h)r\dd r\dd z 
=&~-\int_{D_\ell}
\xi\,u\cdot\nabla(H-h)r\dd r\dd z \\
=&~-2\int_{D_\ell}
\xi r^2u^r\dd r\dd z\\
=&~-2\int_{D_\ell}
\frac{\mathcal L\Psi\,\partial_z \Psi}{r}\dd r\dd z\\ 
=&~ -\int_0^\ell\partial_z
\left(\int_0^1\frac{|\partial_z \Psi|^2-|\partial_r \Psi|^2}{r} \dd r \right)\dd z.
\end{aligned}
\end{equation} 
Noting that the right side integrates to zero over one period, we have
\begin{equation}\label{eq:kin-periodic-convection}
 \int_{D_\ell}  (u\cdot\nabla\xi)(H-h)r\dd r\dd z =0.
\end{equation}

\medskip\noindent
\textbf{Step 3. The viscous term.} 
Since $r\dd r=r^3\dd r/r^2$ and the operator $\mathcal D$
can be integrated by parts with its natural weight $r^3$, we have
\begin{equation}\label{eq:kin-test-green}
\begin{aligned}
\int_{D_\ell} \mathcal D\xi (H-h) r\dd r\dd z= & ~\int_{D_\ell}\xi 
\mathcal D\left(\frac{H-h}{r^2}\right)
r^3\dd r\dd z\\
& +\int_0^\ell
\left.
r^3\left[
\frac{H-h}{r^2}\partial_r\xi
-\xi\,\partial_r\left(\frac{H-h}{r^2}
\right) \right]\right|_{r=0}^{r=1}\dd z.
\end{aligned}
\end{equation}
From $\Psi=Q(1-H^2)$ and \eqref{def:azimuthalv}, we have
\begin{equation}\nonumber\label{eq:kin-xi-H}
\xi=\frac{Q}{r^2}\mathcal L(H^2)
=\frac{2Q}{r^2}
\bigl(H\mathcal LH+|\nabla H|^2\bigr).
\end{equation}
Moreover, noting that $\mathcal D(f/r^2)=\mathcal Lf/r^2$ and
$\mathcal Lh=0$, we have
\begin{equation}\nonumber\label{eq:kin-Dg}
\mathcal D\left(\frac{H-h}{r^2}\right)
=\frac{\mathcal LH}{r^2}.
\end{equation}

To compute the radial boundary term, denote
\begin{equation}\nonumber \label{eq:kin-tau-sigma}
\tau(z):=\partial_rH(1,z).
\end{equation}
At the wall $r=1$, one has $H=h=\partial_z H=0$, and 
\[
\xi(1,z)=2Q\tau(z)^2,\qquad
\left.\partial_r\left( \frac{H-h}{r^2}\right)\right|_{r=1}
=\tau(z)+2.
\]
On the other hand, since 
\[
\partial_z u^r(0,z)=\partial_r u^z(0,z)=0,
\]
we may write
\begin{equation}\label{eq:xi_bounded}
\xi(r,z)
=\int_0^1
\left(\partial_{rz}u^r-\partial_{rr}u^z\right)(tr,z)\dd t 
\end{equation}
and 
\begin{equation}\label{eq:r_xi_bounded}
\partial_r\xi(r,z)
=\int_0^1 t
\left(\partial_{rrz}u^r-\partial_{rrr}u^z\right)(tr,z)\dd t.
\end{equation}
Then the uniform estimates given in Lemma \ref{lem:uniform_u} show that $\xi$ and $\partial_r\xi$ are uniformly bounded. Therefore, the boundary term at the axis vanishes, since the smooth quotient $(H-h)/r^2$ has also bounded value.  

Combining these formulas in \eqref{eq:kin-test-green} and using \eqref{eq:kin-tested-balance}-\eqref{eq:kin-periodic-convection}, we obtain
\begin{equation}\label{eq:kin-raw-viscous-zero}  
\int_{D_\ell} 
\frac{1}{r}\left[ H (\mathcal LH)^2+ |\nabla H|^2\mathcal{L}H\right]\dd r\dd z  -\int_0^\ell\tau^2(\tau+2)\dd z =0. 
\end{equation}

\medskip\noindent
\textbf{Step 4. A lower bound for the viscous term.}
With the radial variable $s=r^2$, we define 
\begin{equation}\nonumber\label{eq:kin-b-definition}
b(s,z):=-\partial_s\widehat H(s,z)\quad\text{ and }\quad
\beta(z):=b(1,z).
\end{equation}
The boundary values $\widehat H(1,z) =0, \widehat H(0,z) =1$ imply
\begin{equation}\nonumber \label{eq:kin-b-normalization}
\int_0^1b(s,z)\dd s=1 \quad \text{ and }\quad 
\partial_z \widehat H (0,z)=\partial_z \widehat H(1,z)=0.
\end{equation}
Straightforward computations give
\begin{equation}\label{eq:kin-b-velocity}
\partial_r H (r,z)=-2rb(r^2,z),\qquad
u^z(r,z)=4QH(r,z)b(r^2,z).
\end{equation}
By \eqref{eq:kin-H-definition}, the nonnegativity of $u^z$ implies $\partial_r H \leq 0$. Consequently, $b\ge0$, and
$\beta\ge0$. In particular, for the Hagen--Poiseuille flow, one has $b=1$.

The change of variable $s=r^2$ gives
\begin{equation}\label{eq:kin-s-derivatives}
\mathcal LH= \partial_{zz}\widehat H -4s\partial_{s}b,\qquad
|\nabla H|^2=4sb^2+(\partial_z \widehat H) ^2\quad\text{ and }\quad \tau =-2\beta.
\end{equation}
Then \eqref{eq:kin-raw-viscous-zero} becomes
\begin{equation}\label{eq:kin-s-raw}
 A_\ell+J_\ell
+8\int_0^\ell(\beta^3-\beta^2)\dd z=0,
\end{equation}
where 
\begin{equation}\label{eq:kin-periodic-A} 
A_\ell :=\int_{D_\ell}\frac{\widehat H}{2s}
(\partial_{zz}\widehat H -4s\partial_{s}b)^2\dd s\dd z\ge0, 
\end{equation}
and 
\begin{equation}\label{eq:kin-periodic-J} 
J_\ell:=\int_{D_\ell}
\left(2b^2+\frac{(\partial_z \widehat H) ^2}{2s}\right)
(\partial_{zz}\widehat H -4s\partial_{s}b)\dd s\dd z. 
\end{equation}
We first compute $J_\ell$. By periodicity,
\begin{equation}\label{eq:kin-s-J-1}
\int_{D_\ell}
  \frac{(\partial_z \widehat H) ^2}{2s}  \partial_{zz}\widehat H
\dd s\dd z= \int_0^\ell \partial_z \left( \int_0^1 \frac{(\partial_z \widehat H) ^3}{6s}   
\dd s \right) \dd z=0.
\end{equation}
Since $\partial_{zs}\widehat H =-\partial_zb$ and
$\partial_z \widehat H(0,z)=\partial_z \widehat H(1,z)=0$, one uses integration by parts to obtain
\begin{equation}\label{eq:kin-s-mixed-z}
\begin{aligned}
-2\int_{D_\ell}(\partial_z \widehat H)^2 \partial_s b \dd s\dd z
=~4\int_{D_\ell}b \partial_z \widehat H  \partial_{zs} \widehat H  \dd s\dd z 
=&~-4\int_{D_\ell}  b\partial_{z }b\partial_{z}\widehat H  \dd s\dd z\\
=&~2\int_{D_\ell} b^2 \partial_{zz}\widehat H \dd s\dd z.
\end{aligned}
\end{equation}
Similarly, 
\begin{equation}\label{eq:kin-s-J-2}
 -8\int_0^1sb^2\partial_s b \dd s = - \frac{8}{3}\int_0^1s\partial_s(b^3)\dd s =\frac83\int_0^1b^3\dd s-\frac83\beta^3.
\end{equation}
Combining  \eqref{eq:kin-periodic-J}-\eqref{eq:kin-s-J-2}, we obtain
\begin{equation}\nonumber 
J_\ell= 4\int_{D_\ell} b^2\partial_{zz}\widehat H\dd s\dd z+\frac83\int_{D_\ell} b^3\dd s\dd z
-\frac83\int_0^\ell\beta^3\dd z. 
\end{equation}
Then \eqref{eq:kin-s-raw} becomes
\begin{equation}\nonumber
\begin{aligned}
0= A_\ell
+4\int_{D_\ell} b^2\partial_{zz}\widehat H \dd s\dd z +\frac83\int_{D_\ell} b^3 -1 \dd s\dd z +\frac83\int_0^\ell 2\beta^3-3\beta^2 +1 \dd z.
\end{aligned}
\end{equation}
Because $b\ge0$ and $\int_0^1b\dd s=1$, we have 
\begin{equation}\label{eq:kin-cubic-factor-1}
\begin{aligned}
\int_0^1 b^3-1 \dd s
=\int_0^1 b^3-3b+2 \dd s=\int_0^1(b-1)^2(b+2)\dd s\ge2\int_0^1(b-1)^2\dd s.
\end{aligned}
\end{equation}
Moreover, $\beta\ge 0$ gives
\begin{equation}\label{eq:beta}
  2\beta^3-3\beta^2+1
=(\beta-1)^2(2\beta+1)\ge0.
\end{equation}
Hence,
\begin{equation}\label{eq:kin-almost-coercivity} 
0\ge A_\ell
+4\int_{D_\ell} b^2\partial_{zz}\widehat H\dd s\dd z
+\frac{16}{3}\int_{D_\ell}(b-1)^2\dd s\dd z. 
\end{equation}
Now we show that the first two terms have a nonnegative sum. Since $\partial_s\widehat H=-b$, one has 
\[
b^2=\widehat H \partial_s b-\partial_s(\widehat H b).
\]
Using this identity, it follows from integration by parts and the boundary conditions $\widehat H(1,z)= \partial_{zz}\widehat H(0,z)=0$ that 
\[
\begin{aligned}
\int_{D_\ell} b^2\partial_{zz}\widehat H\dd s\dd z 
=&~\int_{D_\ell}\widehat H \partial_s b\partial_{zz}\widehat H\dd s\dd z
-\int_{D_\ell} \partial_s(\widehat H b)\partial_{zz }\widehat H  \dd s\dd z\\
=&~\int_{D_\ell}\widehat H \partial_s b\partial_{zz}\widehat H\dd s\dd z
- \int_{D_\ell}  \widehat H b \partial_{ zz }b  \dd s\dd z\\ 
=&~\int_{D_\ell}\widehat H \partial_s b\partial_{zz}\widehat H\dd s\dd z
+ \int_{D_\ell} (b \partial_{z } \widehat H +   \widehat H \partial_{z } b) \partial_z b  \dd s\dd z\\
=&~\int_{D_\ell}\widehat H \partial_s b\partial_{zz}\widehat H\dd s\dd z
+ \int_{D_\ell}  \frac12  \partial_z\widehat H \partial_{z } (b^2) + \widehat H  ( \partial_z b)^2 \dd s\dd z\\ 
=&~\int_{D_\ell}\widehat H \partial_s b\partial_{zz}\widehat H\dd s\dd z
+ \int_{D_\ell}  -\frac12 b^2 \partial_{zz}\widehat H   + \widehat H  ( \partial_z b)^2 \dd s\dd z .
\end{aligned}
\]
Thus,
\begin{equation}\nonumber
\int_{D_\ell} b^2\partial_{zz}\widehat H\dd s\dd z =\frac23\int_{D_\ell}
\widehat H(\partial_s b\partial_{zz}\widehat H+ ( \partial_z b)^2 )\dd s\dd z.
\end{equation}
Since
\[
\begin{aligned}
0\le(\partial_{zz}\widehat H+4s\partial_s b)^2=(\partial_{zz}\widehat H-4s\partial_s b)^2
+16s\partial_s b\partial_{zz}\widehat H,
\end{aligned}
\]
we obtain
\begin{equation}\label{eq:43}
  \partial_s b\partial_{zz}\widehat H \ge - \frac{1}{16 s}(\partial_{zz}\widehat H-4s\partial_s b)^2,
\end{equation}
and hence,
\begin{equation}\nonumber  
\begin{aligned}
\int_{D_\ell} b^2\partial_{zz}\widehat H\dd s\dd z \ge&~ \frac23\int_{D_\ell}
\widehat H \partial_s b\partial_{zz}\widehat H \dd s\dd z
\ge  -  \int_{D_\ell}
 \frac{\widehat H  }{24 s}(\partial_{zz}\widehat H-4s\partial_s b)^2 \dd s\dd z= -\frac1{12}A_\ell. 
\end{aligned}
\end{equation}
Consequently,
\begin{equation}\label{eq:kin-simple-viscous-bound} 
A_\ell+4\int_{D_\ell} b^2\partial_{zz}\widehat H\dd s\dd z  \ge\frac23A_\ell\ge0. 
\end{equation}
Together with \eqref{eq:kin-almost-coercivity}, this gives
\begin{equation}\label{eq:kin-periodic-coercivity} 
0\ge\frac23 A_\ell + \frac{16}{3}\int_{D_\ell}(b-1)^2\dd s\dd z.  
\end{equation}
Both terms are nonnegative, so $b\equiv 1$. 

\medskip\noindent
\textbf{Step 5. Rigidity.} Using \eqref{eq:kin-b-velocity}, one could recover $H$ from $b$ by integration, and obtain
\[H(r,z)=1-r^2.\]
By the definition of $\Psi$, we also have
\[ 
\Psi(r,z) =Q(1-H^2) = Q\left[1-(1-r^2)^2\right]. 
\]
Then $\Psi$ is exactly the stream function of the Hagen--Poiseuille flow. More precisely, using the stream-function representation,
\[
u^r=-\frac{\partial_z \Psi}{r},
\qquad
u^z=\frac{\partial_r \Psi}{r},
\]
we obtain
\[
u^r=0, \qquad u^z = 4Q(1-r^2).
\]
Since $u^\theta=0$, we conclude that
\begin{equation} \nonumber
u(r,z)=4Q(1-r^2)e_z.
\end{equation}
The pressure satisfies
\[
\nabla p=\Delta u -u\cdot \nabla u=-16Qe_z.
\]
Integrating the identity with respect to $z$, we obtain
\begin{equation}\nonumber
p(r,z)=-16Qz+p_0.
\end{equation}
Recalling that $Q=\frac{\Phi}{2\pi}$, we finish the  proof.
\end{proof}

\section{Regularization by an auxiliary Poiseuille flow}
\label{sec:regularization} 

In this section, we consider solutions of \eqref{NS}--\eqref{flux} under the assumptions of Theorem~\ref{thm:main}, without imposing axial periodicity or the additional smoothness assumption \eqref{smooth_widehatH}. To extend the argument of Proposition~\ref{prop:periodic-rigidity}, we introduce the square-root profiles
\[
H(r,z):=\sqrt{1-\frac{\Psi(r,z)}{Q}},
\qquad
\widehat H(s,z):=H(\sqrt{s},z).
\]
Two difficulties arise in this setting. First, the nonnegativity of $u^z$ ensures that $1-\Psi/Q\ge0$, but does not guarantee that $\widehat H$ is smooth in the interior or up to the wall. Second, the integrals over the unbounded axial direction need not converge. To address the first difficulty, we regularize the velocity field by adding a small auxiliary Hagen--Poiseuille flow. The second difficulty is addressed in the next section by introducing a smooth axial cutoff.

Recall that $h(r)=1-r^2$. Let
\begin{equation}\label{eq:reg-Poiseuille}
U_0=4Qh e_z,
\qquad
\Psi_0=Q(1-h^2).
\end{equation}
Then $-\frac{\mathcal L\Psi_0}{r^2}=8Q$, and
\[
 \int_0^1 U_0^z(r)r\dd r= Q=\frac{\Phi}{2\pi}.
\]

For $0<\varepsilon\le1$, define
\begin{equation}\label{eq:reg-fields}  
u_\varepsilon :=u+\varepsilon U_0, \quad
Q_\varepsilon  :=(1+\varepsilon)Q, \quad
\Psi_\varepsilon :=\Psi+\varepsilon\Psi_0, \quad
\xi_\varepsilon :=\xi+8\varepsilon Q. 
\end{equation}
Then one has 
\begin{equation}\label{u_varepsilon}
u_\varepsilon^r=u^r,
\qquad
u_\varepsilon^z=u^z+4\varepsilon Qh.
\end{equation}
Since both $u$ and $U_0$ are divergence free and
satisfy the no-slip boundary condition, so does
$u_\varepsilon$. The normalized flux of $u_\varepsilon$ is $Q_\varepsilon$, that is,
\[
\int_0^1 u_\varepsilon^z(r,z)r\dd r= (1+\varepsilon)Q=Q_\varepsilon.
\]
Furthermore, $\Psi_\varepsilon$ and $\xi_\varepsilon$ are the stream function and normalized vorticity of $u_\varepsilon$, respectively, since 
\[u_\varepsilon^r=-\frac{\partial_z(\Psi +\varepsilon\Psi_0)}{r}, \qquad u_\varepsilon^z=\frac{\partial_r(\Psi +\varepsilon\Psi_0)}{r} \]
and 
\[
\begin{aligned}
\frac{\partial_z u_\varepsilon^r
-\partial_r u_\varepsilon^z}{r} =
\frac{\partial_z u^r-\partial_r u^z}{r}
-\frac{4\varepsilon Qh_r}{r} =\xi+8\varepsilon Q.
\end{aligned}
\]
It is important to observe that $u_\varepsilon$ is not necessarily a solution of the steady Navier--Stokes equations. Nevertheless, since $\xi_\varepsilon=\xi+8\varepsilon Q$, we have
\[
\mathcal D\xi_\varepsilon=\mathcal D\xi,
\qquad
\partial_r\xi_\varepsilon=\partial_r\xi,
\qquad
\partial_z\xi_\varepsilon=\partial_z\xi.
\]
Then it follows from \eqref{eq:kin-xi-equation} and \eqref{u_varepsilon} that  
\begin{equation}\label{eq:reg-exact-vorticity}
 \mathcal D\xi_\varepsilon = u_\varepsilon^r\partial_r\xi_\varepsilon +u_\varepsilon^z\partial_z\xi_\varepsilon -4\varepsilon Qh \partial_z\xi. 
\end{equation} 

We define the square-root variable for the regularized field by
\begin{equation}\label{eq:reg-stream-square}
H_\varepsilon(r,z)
:=\sqrt{1-\frac{\Psi_\varepsilon(r,z)}{Q_\varepsilon}}
=\left(\frac{1-\Psi(r,z)/Q+\varepsilon h^2}
{1+\varepsilon}\right)^{\frac12}.
\end{equation}
As in the periodic case, set $s=r^2$ and
\begin{equation}\label{eq:reg-H-b}
\widehat H_\varepsilon(s,z)
:=H_\varepsilon(\sqrt{s},z).
\end{equation}
Then
\[
\widehat H_\varepsilon(0,z)=1,\qquad
\widehat H_\varepsilon(1,z)=0.
\]
We next  show that $\widehat H_\varepsilon \in  C^\infty([0,1]\times \mathbb{R})$. For $s<1$, we can write
\begin{equation}\label{eq:reg-H-wall}
\widehat H_\varepsilon(s,z)
=\frac{1-s}{\sqrt{1+\varepsilon}}
\sqrt{ \varepsilon+\frac{1-\Psi(\sqrt{s},z)/Q}{(1-s)^2} }.
\end{equation}
Since $u$ is a smooth axisymmetric vector field, its stream function $\Psi(\sqrt{s},z) \in C^\infty([0,1]\times \mathbb{R})$. Note that 
\[
1-\frac{\Psi(r,z)}Q
=\frac1Q\int_r^1 t\,u^z(t,z)\dd t\ge0.
\]
The expression under the last square root is smooth and bounded below by $\varepsilon>0$. Thus, $\widehat H_\varepsilon$ is smooth in $[0,1)\times\mathbb{R}$ and vanishes at $s=1$.  Moreover, the no-slip boundary condition gives 
\[ 
\Psi(1,z) =Q \quad \text{ and }\quad \left.\partial_s\Psi(\sqrt{s},z)\right|_{s=1}
=\frac12u^z(1,z)=0.
\]
Taylor's formula therefore shows that the quotient
\[
\frac{1-\Psi(\sqrt{s},z)/Q}{(1-s)^2}
\]
extends smoothly to $s=1$. Thus $\widehat H_\varepsilon$ is smooth up to the wall $s=1$. 

We now set
\begin{equation}\label{eq:reg-b}
b_\varepsilon(s,z):=-\partial_s\widehat H_\varepsilon(s,z).
\end{equation}
Differentiating \eqref{eq:reg-stream-square} gives, for $s<1$,
\[
2\widehat H_\varepsilon b_\varepsilon
=\frac{u^z(\sqrt{s},z)/(2Q)+2\varepsilon(1-s)}{1+\varepsilon}
\ge0.
\]
Since $\widehat H_\varepsilon>0$ for $s<1$,
$b_\varepsilon\ge0$ there, and the same holds at $s=1$
by continuity. Finally,
\[
\int_0^1 b_\varepsilon(s,z)\dd s
=\widehat H_\varepsilon(0,z)-\widehat H_\varepsilon(1,z)=1.
\]

The following lemma collects some uniform in $\varepsilon$ estimates for the regularized fields that will be used in later cutoff estimates.
\begin{lemma}\label{lem:reg-uniform}
There is a constant $C$, depending on $u$, but independent of $0<\varepsilon\le1$, such that
\begin{equation}\label{eq:reg-uniform-first}
0\le b_\varepsilon\le C,\qquad
|\partial_r H_{\varepsilon}|\le Cr,\qquad
|\partial_z H_{\varepsilon}|\le C.
\end{equation}
For some fixed $r_* \in (0,1)$, independent of $\varepsilon$,
\begin{equation}\label{eq:reg-uniform-axis}
|(H_\varepsilon - h )(r, z)|+|\partial_z H_{\varepsilon}(r,z)|
\le Cr^2,\qquad 0\le r\le r_*.
\end{equation}
Moreover,
\begin{equation}\label{eq:reg-uniform-integral}
\sup_{z\in\mathbb R}
\int_0^1\frac{H_\varepsilon
|\nabla H_\varepsilon|^2}{r}\dd r\le C,
\end{equation}
and
\begin{equation}\label{eq:xi-uniform}
|\xi_\varepsilon(r,z)|+ |\partial_r\xi_\varepsilon(r,z)|
+|\partial_z\xi_\varepsilon(r,z)|\le C.
\end{equation}
\end{lemma}

\begin{proof} The proof is  divided into several steps.

\medskip\noindent
\textbf{ Step 1. Bound for $b_\varepsilon$.}
From \eqref{eq:reg-stream-square}, we have 
\[
-\partial_s(\widehat H_\varepsilon^2)
=\frac{u^z(\sqrt{s},z)/(2Q)+2\varepsilon(1-s)}
{1+\varepsilon}\ge0.
\]
For $s>0$, since $u$ is smooth and axisymmetric, we have 
\[
\partial_su^z(\sqrt{s},z)
=\frac{\partial_r u^z (\sqrt{s},z)}{2\sqrt{s}}
=\frac12\int_0^1
\partial_{rr}u^z (t\sqrt{s},z)\dd t.
\]
This identity also holds at $s=0$ by continuity.
Lemma~\ref{lem:uniform_u} therefore gives a constant
$L\ge1$, independent of $\varepsilon$, such that
\[
\left|\partial_{ss}
(\widehat H_\varepsilon^2)\right|\le L.
\]
Since $-\partial_s(\widehat H_\varepsilon^2)$
is nonnegative and vanishes at $s=1$,
\[
0\le-\partial_s(\widehat H_\varepsilon^2)
\le L(1-s).
\]
The Lipschitz bounds imply that 
\[
\begin{aligned}
 \widehat H_\varepsilon^2(s,z) 
=&~\int_s^1 -\partial_t
(\widehat H^2_\varepsilon(t,z) ) \dd t\\
\ge&~\int_s^{s-\partial_s(\widehat H_\varepsilon^2)/L} -\partial_s
(\widehat H^2_\varepsilon(s,z) )  -L(t-s)\dd t\\
\ge&~
\frac{|\partial_s
(\widehat H^2 _\varepsilon(s,z) )|^2}{2L}.
\end{aligned}
\] 
Since
\[
b_\varepsilon
=-\frac{\partial_s(\widehat H_\varepsilon^2)}
{2\widehat H_\varepsilon},
\]
we obtain 
\[ 0\le b_\varepsilon\le\sqrt{L/2}.\] The bound also extends to $s=1$ by continuity. Recalling that $\partial_r H_{\varepsilon }
=-2r b_\varepsilon(r^2,z)$, one has 
\[ |\partial_r H_{\varepsilon }|\le Cr.\]

\medskip\noindent
\textbf{Step 2. Axial derivative estimates for $H_\varepsilon$.} We use the following elementary inequality.
Suppose that $f\in C^2(\mathbb R)$ satisfies
\[
f(z)\ge0,
\qquad
|f''(z)|\le M
\quad\text{for all }z\in\mathbb R,
\]
where $M>0$. Then
\begin{equation}\label{eq:reg-nonnegative-inequality}
|f'(z)|^2\le2Mf(z).
\end{equation}
Indeed, Taylor's expansion gives
\[
f(z+t)
\le f(z)+f'(z)t+\frac M2t^2.
\]
Choosing $t=-\frac{f'(z)}M$ and using $f(z+t)\ge0$, we obtain
\[
0\le f(z)-\frac{|f'(z)|^2}{2M},
\]
which proves \eqref{eq:reg-nonnegative-inequality}.

Differentiating \eqref{eq:reg-stream-square}
twice in $z$ gives
\[
\partial_{zz}(\widehat H_\varepsilon^2)(s,z)
=\frac1{2Q(1+\varepsilon)}
\int_s^1
\partial_{zz}u^z(\sqrt{t},z)\dd t.
\]
Then the uniform estimates for velocity field imply $|\partial_{zz}(\widehat H_\varepsilon^2)|
\le C$. Since $\widehat H_\varepsilon^2\ge0$, the inequality \eqref{eq:reg-nonnegative-inequality} gives
\[
|\partial_z(\widehat H_\varepsilon^2)|^2
\le C\widehat H_\varepsilon^2.
\]
Consequently,
\[
|\partial_z H_{\varepsilon }|\le C.
\]

\medskip\noindent
\textbf{Step 3. Estimates near the axis.} Since $H_\varepsilon(0,z)-h(0)=0$ and $|\partial_r( H_{\varepsilon}-h)|\le Cr$, integration from the axis yields
\[
|(H_\varepsilon - h)(r,z)|\le Cr^2.
\]
Also, noting that $\widehat H_\varepsilon^2(0,z) =1$ and
\[ |\partial_s(\widehat H_\varepsilon^2)|=2|\widehat H_\varepsilon \partial_s \widehat H_\varepsilon| \leq 2|b_\varepsilon| \le C,\]
there exists $s_*>0$, independent of
$\varepsilon$, such that
\[
\widehat H_\varepsilon^2 (s,z) \ge\frac12,\quad s\in [0,s_*].
\]
On the other hand, since
\[
\partial_z(\widehat H_\varepsilon^2)(s,z)
=-\frac1{2Q(1+\varepsilon)}
\int_0^s\partial_zu^z(\sqrt{t},z)\dd t,
\]
we have
\[
|\partial_z(\widehat H_\varepsilon^2)|
\le Cs.
\]
Therefore,
\[
|\partial_z H_{\varepsilon}(r,z)|\le Cr^2
\qquad 0\leq  r\le\sqrt{s_*} .
\]
This proves \eqref{eq:reg-uniform-axis}.

\medskip\noindent
\textbf{Step 4. The remaining estimates.} Near the axis, the estimates \eqref{eq:reg-uniform-first} and \eqref{eq:reg-uniform-axis} give
\[
|\nabla H_\varepsilon|^2
\le C(r^2+r^4).
\]
Away from the axis,
$|\nabla H_\varepsilon|\le C$.
Since $0\le H_\varepsilon\le1$, we split the radial integral at $r_*$ and obtain 
\[\begin{aligned}
\int_0^1 \frac{H_\varepsilon|\nabla H_\varepsilon|^2}{r}\dd r \leq  \int_0^{r_*} C(r+r^3)\dd r+ \int_{r_*}^1 \frac{C}{r_*}\dd r \leq C.
\end{aligned} \]
This gives \eqref{eq:reg-uniform-integral}.

Finally, similar to \eqref{eq:xi_bounded}-\eqref{eq:r_xi_bounded}, one has also 
\[
\partial_z\xi(r,z)=\int_0^1 \left( \partial_{rzz}u^r(tr,z) -\partial_{rrz}u^z(tr,z) \right)\dd t.
\]
By Lemma~\ref{lem:uniform_u}, $\xi$, $\partial_r \xi$ and $\partial_z \xi$ are uniformly bounded. Since
\[
\xi_\varepsilon=\xi+8\varepsilon Q ,
\]
we obtain \eqref{eq:xi-uniform}. This completes the proof of Lemma~\ref{lem:reg-uniform}.
\end{proof} 

\section{Analysis for flows in infinitely long pipes}
\label{sec:axial-cutoff}

In this section, we prove Theorem \ref{thm:main} for the nonperiodic case. Unlike the periodic case, the corresponding integrals over the entire pipe need not be finite. Instead, we introduce an axial cutoff and derive estimates that are uniform both in the regularization parameter $\varepsilon$ and in the cutoff radius $R$.

Choose a nonnegative function $\chi\in C_c^\infty(\mathbb R)$ satisfying
\[
0\le\chi\le1,\qquad
\chi(z)=1\quad\text{for }|z|\le1,
\qquad
\chi(z)=0\quad\text{for }|z|\ge2.
\]
For $R\ge1$, define
\begin{equation}\nonumber
\chi_R(z):=\chi\left(\frac zR\right).
\end{equation}
Then one has
\begin{equation}\label{eq:cutoff-derivatives} 
\chi_R=1\,\,\text{on }[-R,R],
\quad
\operatorname{supp}\chi_R\subset[-2R,2R],
\quad \|\chi_R'\|_{L^\infty}\le\frac CR,
\quad
 \text{and}\,\,\|\chi_R''\|_{L^\infty}\le\frac C{R^2}. 
\end{equation}

Define
\begin{equation}\label{eq:cutoff-X} 
X_\varepsilon(R)
:=
\int_{-R}^R\int_0^1
(b_\varepsilon(s,z)-1)^2\dd s\dd z,
\end{equation}
where $b_\varepsilon$ is defined in \eqref{eq:reg-b}. By Lemma~\ref{lem:reg-uniform}, the functions
$b_\varepsilon$ are uniformly bounded.

 Our main estimate is the following.
\begin{lemma}
\label{lem:uniform-axial-cutoff}
There exists a constant $C>0$, depending on
the solution $u$, but independent
of $\varepsilon\in(0,1]$ and $R\ge1$, such that
\begin{equation}\label{eq:cutoff-main} 
X_\varepsilon(R) \le \frac{C}{\sqrt R} \sqrt{X_\varepsilon(2R)} +\frac CR+C\varepsilon R. 
\end{equation}
\end{lemma}

\begin{proof} 
The proof is divided into five steps. 

\medskip\noindent
\textbf{Step 1. Energy equality for the vorticity equation.}  

Multiplying \eqref{eq:reg-exact-vorticity} by
$\chi_R(H_\varepsilon-h)$ and integrating the result equation  over $D:=(0,1)\times\mathbb R$ with respect to the measure $r\dd r\dd z$, we obtain
\begin{equation}\label{eq:reg-cutoff-tested}
\begin{aligned} 
 \int_D
 \chi_R \mathcal D\xi_\varepsilon 
 (H_\varepsilon-h)r\dd  r\dd z 
=&~ 
 \int_D
 \chi_R(u_\varepsilon\cdot\nabla\xi_\varepsilon)
 (H_\varepsilon-h)r\dd  r\dd z\\
& ~- 4\varepsilon Q 
 \int_D
 \chi_Rh\,\partial_z\xi \,(H_\varepsilon-h)r
 \dd  r\dd z.
\end{aligned}
\end{equation}

Since $\Psi_\varepsilon=Q_\varepsilon(1-H_\varepsilon^2)$,
the stream-function representation gives
\begin{equation}\nonumber\label{eq:reg-cutoff-transport-profile}
u_\varepsilon\cdot\nabla H_\varepsilon=0,
\qquad
u_\varepsilon\cdot\nabla(H_\varepsilon-h)
=2ru_\varepsilon^r.
\end{equation}
Using this and following the proof for the convection term in Proposition~\ref{prop:periodic-rigidity}, we have
\begin{equation}\label{eq:reg-cutoff-convection}
\begin{aligned}
  &~\int_D
 \chi_R(u_\varepsilon\cdot\nabla\xi_\varepsilon)
 (H_\varepsilon-h)r\dd  r\dd z\\
  =&~ -\int_D
 \chi_R u_\varepsilon\cdot\nabla 
 (H_\varepsilon-h) \xi_\varepsilon r\dd  r\dd z - \int_D
 \chi_R' u_\varepsilon^z  (H_\varepsilon-h) \xi_\varepsilon r\dd  r\dd z  \\
 =&~ -\int_{\mathbb R} \chi_R \partial_z\left( \int_0^1 \frac{|\partial_z\Psi_\varepsilon|^2
       -|\partial_r\Psi_\varepsilon|^2}{r} \dd r\right) \dd z - \int_D
 \chi_R' u_\varepsilon^z  (H_\varepsilon-h) \xi_\varepsilon r\dd  r\dd z  \\
=&~ 
 \int_D
 \chi_R'
 \left(
 \frac{|\partial_z\Psi_\varepsilon|^2
       -|\partial_r\Psi_\varepsilon|^2}{r}
 -\xi_\varepsilon u_\varepsilon^z
       (H_\varepsilon-h)r
 \right)\dd r\dd z.
\end{aligned}
\end{equation} 
Here we used
\begin{equation}\label{eq:reg-cutoff-vorticity-stream}
\xi_\varepsilon=-\frac{\mathcal L\Psi_\varepsilon}{r^2}\quad \text{ and }\quad  u_\varepsilon^r=-\frac{\partial_z\Psi_\varepsilon}{r} .
\end{equation} 

For the viscous term, integration by parts with respect to the natural weight $r^3$ of $\mathcal D$ gives 
\begin{equation}\label{eq:reg-cutoff-green}
\begin{aligned}
&~\int_D \chi_R \mathcal D\xi_\varepsilon (H_\varepsilon-h) r\dd r\dd z\\
= & ~\int_D \chi_R \xi_\varepsilon 
\mathcal D\left(\frac{H_\varepsilon-h}{r^2}\right)
r^3\dd r\dd z + \int_D \xi_\varepsilon
 \left(
 2\chi_R'\partial_zH_\varepsilon
 +\chi_R''(H_\varepsilon-h)
 \right)r \dd r\dd z\\
&~+  \int_{\R}
\left. \chi_R
r^3\left[
\frac{H_\varepsilon-h}{r^2}\partial_r\xi_\varepsilon
-\xi_\varepsilon\partial_r\left(\frac{H_\varepsilon-h}{r^2}
\right) \right]\right|_{r=0}^{r=1}\dd z\\
=&~2Q_\varepsilon\int_D  \frac{\chi_R}{r}\left[ H_\varepsilon (\mathcal LH_\varepsilon)^2+ |\nabla H_\varepsilon|^2\mathcal{L}H_\varepsilon\right]\dd r\dd z  -2Q_\varepsilon \int_\R \chi_R \tau_\varepsilon^2(\tau_\varepsilon+2)\dd z\\
&~+ \int_D \xi_\varepsilon
 \left(
 2\chi_R'\partial_zH_\varepsilon
 +\chi_R''(H_\varepsilon-h)
 \right)r \dd r\dd z,
\end{aligned}
\end{equation}
Here the boundary contribution at $r=0$ vanishes for any fixed $\varepsilon>0$,  since $(H_\varepsilon-h)/r^2$ extends smoothly and evenly across the axis, and $\xi_\varepsilon,\partial_r\xi_\varepsilon$
are bounded. At $r=1$, \eqref{eq:reg-cutoff-vorticity-stream} gives 
\begin{equation}\nonumber
\xi_\varepsilon(1,z)=2Q_\varepsilon\tau_\varepsilon^2\qquad \text{ where }\tau_\varepsilon:=\partial_r H_\varepsilon(1,z).
\end{equation}
Combining \eqref{eq:reg-cutoff-tested}, \eqref{eq:reg-cutoff-convection}, and \eqref{eq:reg-cutoff-green}, we obtain
\begin{equation}\label{eq:reg-cutoff-balance}
\begin{aligned}
  &~A_{R,\varepsilon}+J_{R,\varepsilon}  - \int_\R \chi_R \tau_\varepsilon^2(\tau_\varepsilon+2)\dd z\\ 
=&~\frac{1}{2Q_\varepsilon}\int_D
 \chi_R'
 \left(
 \frac{|\partial_z\Psi_\varepsilon|^2
       -|\partial_r\Psi_\varepsilon|^2}{r}
 -\xi_\varepsilon u_\varepsilon^z
       (H_\varepsilon-h)r
 \right)\dd r\dd z \\
 &- \frac{1}{2Q_\varepsilon}\int_D \xi_\varepsilon
 \left(
 2\chi_R'\partial_zH_\varepsilon
 +\chi_R''(H_\varepsilon-h)
 \right)r \dd r\dd z \\
 &-  \frac{2\varepsilon Q }{ Q_\varepsilon}
 \int_D
 \chi_Rh\,\partial_z\xi \,(H_\varepsilon-h)r
 \dd  r\dd z,
\end{aligned}
\end{equation}
where
\begin{equation}\label{eq:reg-cutoff-A}
A_{R,\varepsilon}:= \int_D  \frac{\chi_R}{r} H_\varepsilon (\mathcal LH_\varepsilon)^2 \dd r\dd z
\end{equation}
and 
\begin{equation}\label{eq:reg-cutoff-J}
J_{R,\varepsilon}:=\int_D  \frac{\chi_R}{r} |\nabla H_\varepsilon|^2\mathcal{L}H_\varepsilon \dd r\dd z.
\end{equation}
\medskip\noindent
\textbf{Step 2. A lower bound for the viscous term.}
To estimate the left-hand side of \eqref{eq:reg-cutoff-balance},  we define also 
\begin{equation}\nonumber
\beta_\varepsilon(z)=b_\varepsilon(1,z).
\end{equation}
By \eqref{eq:reg-b} and the boundary values of $\widehat H_\varepsilon$, it holds that
\begin{equation}\label{eq:reg-cutoff-profile-properties}
\int_0^1 b_\varepsilon(s,z)\dd s=1,\quad
\partial_z\widehat H_\varepsilon(0,z)
=\partial_z\widehat H_\varepsilon(1,z)=0,\quad
\text{and}\,\,\tau_\varepsilon=-2\beta_\varepsilon.
\end{equation}
The identities in \eqref{eq:kin-s-derivatives} also hold
for the regularized quantities. Consequently,
\begin{equation}\label{eq:reg-cutoff-J-in-s}
\begin{aligned}
J_{R,\varepsilon} =&~
 \int_D
 \chi_R
 \left(
 2b_\varepsilon^2
 +\frac{(\partial_z\widehat H_\varepsilon)^2}{2s}
 \right)
 \left(
 \partial_{zz}\widehat H_\varepsilon
 -4s\partial_s b_\varepsilon
 \right)\dd s\dd z\\
 =&
 \int_D
 \chi_R
 \left(
 2b_\varepsilon^2  \partial_{zz}\widehat H_\varepsilon
 +\frac{(\partial_z\widehat H_\varepsilon)^2}{2s} \partial_{zz}\widehat H_\varepsilon-  8s b_\varepsilon^2 \partial_s b_\varepsilon 
  -2(\partial_z\widehat H_\varepsilon)^2 \partial_s b_\varepsilon  
 \right)\dd s\dd z.
\end{aligned}
\end{equation}
For the purely axial term in \eqref{eq:reg-cutoff-J-in-s}, integration by parts gives
\begin{equation}\label{eq:reg-cutoff-axial-cubic}
\begin{aligned}
 \int_D
 \chi_R
 \frac{(\partial_z\widehat H_\varepsilon)^2}{2s}
 \partial_{zz}\widehat H_\varepsilon\dd  s\dd z =&~
 \frac16\int_D
 \frac{\chi_R}{s}
 \partial_z\left((\partial_z\widehat H_\varepsilon)^3\right)
 \dd s\dd z\\
=&~
 -\frac16\int_D
 \chi_R'\frac{(\partial_z\widehat H_\varepsilon)^3}{s}
 \dd  s\dd z.
\end{aligned}
\end{equation}
By \eqref{eq:kin-s-J-2}, one has 
\begin{equation}\label{eq:reg-cutoff-radial-cubic}
 \int_0^1-8
s b_\varepsilon^2\partial_s b_\varepsilon\dd  s
=
\frac83\int_0^1b_\varepsilon^3\dd  s
-\frac83 \beta_\varepsilon^3.
\end{equation}
For the mixed term, using
$\partial_z\widehat H_\varepsilon(0,z)
=\partial_z\widehat H_\varepsilon(1,z)=0$
and
$\partial_{sz}\widehat H_\varepsilon=-\partial_zb_\varepsilon$,
we obtain
\begin{equation}\label{eq:reg-cutoff-mixed-expansion}
\begin{aligned}
 -2\int_D
 \chi_R(\partial_z\widehat H_\varepsilon)^2
 \partial_s b_\varepsilon\dd  s\dd z =&~
 4\int_D
 \chi_Rb_\varepsilon
 \partial_z\widehat H_\varepsilon
 \partial_{sz}\widehat H_\varepsilon\dd  s\dd z\\
=&~
 -2\int_D
 \chi_R\partial_z\widehat H_\varepsilon
 \partial_z(b_\varepsilon^2)\dd  s\dd z\\
=&~
 2\int_D
 \chi_Rb_\varepsilon^2
 \partial_{zz}\widehat H_\varepsilon\dd  s\dd z
 +2\int_D
 \chi_R'b_\varepsilon^2
 \partial_z\widehat H_\varepsilon\dd  s\dd z.
\end{aligned}
\end{equation}
Combining \eqref{eq:reg-cutoff-J-in-s}-\eqref{eq:reg-cutoff-mixed-expansion} with the wall contribution
in \eqref{eq:reg-cutoff-green}, and using $\tau_\varepsilon=-2\beta_\varepsilon$, we find
\begin{equation}\label{eq:reg-cutoff-cubic-expansion}
\begin{aligned}
 &~A_{R,\varepsilon}+ J_{R,\varepsilon} -\int_{\mathbb R}\chi_R \tau_\varepsilon ^2
 (\tau_\varepsilon+2 )\dd z \\
=&~A_{R,\varepsilon}+ 
 4\int_D
 \chi_Rb_\varepsilon^2
 \partial_{zz}\widehat H_\varepsilon\dd  s\dd z\\
&~ +\frac83\int_D
 \chi_R(b_\varepsilon^3-1)\dd  s\dd z 
 +\frac83\int_{\mathbb R}\chi_R
 \left(
 2\beta_\varepsilon^3
 -3\beta_\varepsilon^2+1
 \right)\dd z\\
&~
 +2\int_D
 \chi_R'b_\varepsilon^2
 \partial_z\widehat H_\varepsilon\dd  s\dd z
 -\frac16\int_D
 \chi_R'\frac{(\partial_z\widehat H_\varepsilon)^3}{s}
 \dd  s\dd z.
\end{aligned}
\end{equation} 
We now estimate the mixed term involving $b_\varepsilon^2\partial_{zz}\widehat H_\varepsilon$ on the right-hand side of \eqref{eq:reg-cutoff-cubic-expansion}. Since
\begin{equation}\nonumber 
b_\varepsilon^2
=
\widehat H_\varepsilon\partial_s b_\varepsilon
-\partial_s(\widehat H_\varepsilon b_\varepsilon),
\end{equation}
integration by parts in $s$ gives
\begin{equation}\label{eq:reg-cutoff-mixed-s-ibp}
\begin{aligned}
 \int_D
 \chi_Rb_\varepsilon^2
 \partial_{zz}\widehat H_\varepsilon\dd  s\dd z 
= 
 \int_D
 \chi_R\widehat H_\varepsilon
 \partial_s b_\varepsilon
 \partial_{zz}\widehat H_\varepsilon\dd  s\dd z
 -\int_D
 \chi_R\widehat H_\varepsilon b_\varepsilon
 \partial_{zz}b_\varepsilon\dd  s\dd z.
\end{aligned}
\end{equation}
The boundary terms vanish because
$\widehat H_\varepsilon(1,z)=0$ and
$\partial_{zz}\widehat H_\varepsilon(0,z)=0$.
Integrating the last term by parts in $z$, we have
\begin{equation}\label{eq:reg-cutoff-mixed-z-ibp}
\begin{aligned}
&-\int_D
 \chi_R\widehat H_\varepsilon b_\varepsilon
 \partial_{zz}b_\varepsilon\dd  s\dd z\\
=&~
 \int_D
 \chi_R\widehat H_\varepsilon
 (\partial_zb_\varepsilon)^2\dd  s\dd z +\frac12\int_D
 \chi_R\partial_z\widehat H_\varepsilon
 \partial_z(b_\varepsilon^2)\dd  s\dd z +\frac12\int_D
 \chi_R'\widehat H_\varepsilon
 \partial_z(b_\varepsilon^2)\dd  s\dd z\\
=&~
 \int_D
 \chi_R\widehat H_\varepsilon
 (\partial_zb_\varepsilon)^2\dd  s\dd z
 -\frac12\int_D
 \chi_Rb_\varepsilon^2
 \partial_{zz}\widehat H_\varepsilon\dd  s\dd z\\
&\quad
 -\int_D
 \chi_R'b_\varepsilon^2
 \partial_z\widehat H_\varepsilon\dd  s\dd z
 -\frac12\int_D
 \chi_R''\widehat H_\varepsilon b_\varepsilon^2
 \dd  s\dd z.
\end{aligned}
\end{equation}
Combining \eqref{eq:reg-cutoff-mixed-s-ibp} and \eqref{eq:reg-cutoff-mixed-z-ibp} gives  
\begin{equation}\nonumber
\begin{aligned}
 \int_D
 \chi_Rb_\varepsilon^2
 \partial_{zz}\widehat H_\varepsilon\dd  s\dd z 
=&~
 \frac23\int_D
 \chi_R\widehat H_\varepsilon
 \left(
 \partial_s b_\varepsilon
 \partial_{zz}\widehat H_\varepsilon
 +(\partial_zb_\varepsilon)^2
 \right)\dd s\dd z\\
&~
 -\frac23\int_D
 \chi_R'b_\varepsilon^2
 \partial_z\widehat H_\varepsilon\dd  s\dd z
 -\frac13\int_D
 \chi_R''\widehat H_\varepsilon b_\varepsilon^2
 \dd  s\dd z.
\end{aligned}
\end{equation}
Substituting this into \eqref{eq:reg-cutoff-cubic-expansion} gives
\begin{equation}\label{eq:reg-cutoff-rearranged}
\begin{aligned}
 &~A_{R,\varepsilon}+ J_{R,\varepsilon} -\int_{\mathbb R}\chi_R \tau_\varepsilon ^2
 (\tau_\varepsilon+2 )\dd z \\
=&~A_{R,\varepsilon}+  \frac83\int_D
 \chi_R\widehat H_\varepsilon
 \left(
 \partial_s b_\varepsilon
 \partial_{zz}\widehat H_\varepsilon
 +(\partial_zb_\varepsilon)^2
 \right)\dd s\dd z\\
 &~+\frac83\int_D
 \chi_R(b_\varepsilon^3-1)\dd  s\dd z
 +\frac83\int_{\mathbb R}\chi_R
 \left(
 2\beta_\varepsilon^3
 -3\beta_\varepsilon^2+1
 \right)\dd z\\
&~
 -\frac23\int_D
 \chi_R'b_\varepsilon^2
 \partial_z\widehat H_\varepsilon\dd  s\dd z
 -\frac43\int_D
 \chi_R''\widehat H_\varepsilon b_\varepsilon^2
 \dd  s\dd z 
 -\frac16\int_D
 \chi_R'\frac{(\partial_z\widehat H_\varepsilon)^3}{s}
 \dd  s\dd z.
\end{aligned}
\end{equation} 
As in \eqref{eq:43}, expanding the nonnegative square
$(\partial_{zz}\widehat H_\varepsilon+4s\partial_s b_\varepsilon)^2$
gives, 
\begin{equation}\nonumber
\partial_s b_\varepsilon
\partial_{zz}\widehat H_\varepsilon
\ge
-\frac1{16s}
\left(
\partial_{zz}\widehat H_\varepsilon
-4s\partial_s b_\varepsilon
\right)^2,\qquad \text{ for }s>0.
\end{equation} 
This, together with the definition \eqref{eq:reg-cutoff-A} of $A_{R,\varepsilon}$, implies that 
\begin{equation}\label{eq:reg-cutoff-mixed-lower-bound}
\begin{aligned}
\frac83\int_D
 \chi_R\widehat H_\varepsilon 
 \partial_s b_\varepsilon
 \partial_{zz}\widehat H_\varepsilon
  \dd s\dd z 
\ge &~ - \int_D
 \chi_R
 \frac{\widehat H_\varepsilon  }{6s}(\partial_{zz}\widehat H_\varepsilon-4s\partial_s b_\varepsilon)^2 \dd s\dd z= -\frac13A_{R,\varepsilon},
\end{aligned}
\end{equation}
Combining \eqref{eq:reg-cutoff-rearranged} and \eqref{eq:reg-cutoff-mixed-lower-bound}, we obtain 
\begin{equation}\label{eq:reg-cutoff-coercive-bound}
\begin{aligned}
 &~A_{R,\varepsilon}+ J_{R,\varepsilon} -\int_{\mathbb R}\chi_R \tau_\varepsilon ^2
 (\tau_\varepsilon+2 )\dd z \\
\ge &~\frac23A_{R,\varepsilon}+  \frac83\int_D
 \chi_R\widehat H_\varepsilon 
  (\partial_zb_\varepsilon)^2\dd s\dd z \\
  &~+ \frac83\int_D
 \chi_R(b_\varepsilon^3-1)\dd  s\dd z
 +\frac83\int_{\mathbb R}\chi_R
 \left(
 2\beta_\varepsilon^3
 -3\beta_\varepsilon^2+1
 \right)\dd z\\
&~
 -\frac23\int_D
 \chi_R'b_\varepsilon^2
 \partial_z\widehat H_\varepsilon\dd  s\dd z
 -\frac43\int_D
 \chi_R''\widehat H_\varepsilon b_\varepsilon^2
 \dd  s\dd z 
 -\frac16\int_D
 \chi_R'\frac{(\partial_z\widehat H_\varepsilon)^3}{s}
 \dd  s\dd z.
\end{aligned}
\end{equation}

By \eqref{eq:reg-uniform-first} and
\eqref{eq:reg-cutoff-profile-properties}, we have $b_\varepsilon\ge0$ and
$\int_0^1b_\varepsilon\dd s=1$. Then, similar to 
\eqref{eq:kin-cubic-factor-1} and \eqref{eq:beta}, it holds that
\begin{equation}\label{eq:reg-cutoff-cubic-coercivity}
\int_0^1(b_\varepsilon^3-1)\dd s
=\int_0^1(b_\varepsilon-1)^2(b_\varepsilon+2)\dd s
\ge2\int_0^1(b_\varepsilon-1)^2\dd s,
\end{equation}
and 
\begin{equation}\label{eq:reg-cutoff-wall-positivity}
2\beta_\varepsilon^3-3\beta_\varepsilon^2+1
=(\beta_\varepsilon-1)^2(2\beta_\varepsilon+1)\ge0.
\end{equation}
Combining \eqref{eq:reg-cutoff-coercive-bound}-
\eqref{eq:reg-cutoff-wall-positivity} with the energy equality
\eqref{eq:reg-cutoff-balance}, and using $A_{R,\varepsilon}\ge0$,
we obtain 
\begin{equation} \label{eq:reg-cutoff-viscous-lower-bound}
\begin{aligned}
 &~ \frac{16}{3}\int_D
 \chi_R(b_\varepsilon -1)^2\dd  s\dd z\\
   \leq &~
 \frac23\int_D
 \chi_R'b_\varepsilon^2
 \partial_z\widehat H_\varepsilon\dd  s\dd z
 + \frac43\int_D
 \chi_R''\widehat H_\varepsilon b_\varepsilon^2
 \dd  s\dd z 
 + \frac16\int_D
 \chi_R'\frac{(\partial_z\widehat H_\varepsilon)^3}{s}
 \dd  s\dd z\\
  &~+\frac{1}{2Q_\varepsilon}\int_D
 \chi_R'
 \left(
 \frac{|\partial_z\Psi_\varepsilon|^2
       -|\partial_r\Psi_\varepsilon|^2}{r}
 -\xi_\varepsilon u_\varepsilon^z
       (H_\varepsilon-h)r
 \right)\dd r\dd z \\
 &- \frac{1}{2Q_\varepsilon}\int_D  
 \xi_\varepsilon
 \left(
 2\chi_R'\partial_zH_\varepsilon
 +\chi_R''(H_\varepsilon-h)
 \right)r\dd r\dd z \\
 &-  \frac{2\varepsilon Q }{ Q_\varepsilon}
 \int_D
 \chi_Rh\,\partial_z\xi \,(H_\varepsilon-h)r
 \dd  r\dd z.
\end{aligned}
\end{equation}
Since $\chi_R\ge0$ and $\chi_R=1$ on $[-R,R]$, we have
\begin{equation}\label{eq:reg-cutoff-controls-X}
X_\varepsilon(R)
\le \int_D\chi_R(b_\varepsilon-1)^2\dd s\dd z.
\end{equation} 

\medskip\noindent
\textbf{Step 3. The three profile cutoff terms.} 
We now establish estimates that control both profile deviations in terms of \(X_\varepsilon(2R)\). These estimates will be used repeatedly to bound the axial cutoff terms on the right-hand side of \eqref{eq:reg-cutoff-viscous-lower-bound}.

By \eqref{eq:reg-b} and $\widehat H_\varepsilon(1,z)=0$, we have
\begin{equation}\label{eq:cutoff52-profile-primitive}
\widehat H_\varepsilon(s,z)-(1-s)
=\int_s^1(b_\varepsilon(t,z)-1)\dd t.
\end{equation}
Applying the Cauchy--Schwarz inequality to
\eqref{eq:cutoff52-profile-primitive} gives
\begin{equation}\label{eq:cutoff52-section-L1}
\int_0^1|\widehat H_\varepsilon(s,z)-(1-s)|
+|b_\varepsilon(s,z)-1| \dd s \le
C\left(
\int_0^1(b_\varepsilon(s,z)-1)^2\dd s
\right)^{\frac12}.
\end{equation}
Integrating \eqref{eq:cutoff52-section-L1} over $[-2R,2R]$ and applying the
Cauchy--Schwarz inequality once more, we obtain
\begin{equation}\label{eq:cutoff52-basic-L1}
\int_{-2R}^{2R}\int_0^1 
|\widehat H_\varepsilon-(1-s)|
+|b_\varepsilon-1| \dd s\dd z
\le C\sqrt{R X_\varepsilon(2R)}.
\end{equation}
Changing variables $s=r^2$ also yields
\begin{equation}\label{eq:cutoff52-radial-L1}
\int_{-2R}^{2R}\int_0^1
 \left(
|H_\varepsilon-h|
+|b_\varepsilon(r^2,z)-1|
\right) r \dd r\dd z
\le C\sqrt{R X_\varepsilon(2R)}.
\end{equation}

Now we estimate the terms on the right-hand side of \eqref{eq:reg-cutoff-viscous-lower-bound} in terms of $X_\varepsilon(2R)$.

By Lemma~\ref{lem:reg-uniform},
\[
0\le\widehat H_\varepsilon\le1,
\qquad
0\le b_\varepsilon\le C,
\qquad
|\partial_z\widehat H_\varepsilon|\le C.
\]
Subtracting the constant $1$ from $b_\varepsilon^2$
and integrating by parts in $z$, we obtain
\begin{equation}\nonumber\label{eq:cutoff52-profile-first-identity}
\begin{aligned}
\int_D\chi_R'b_\varepsilon^2
\partial_z\widehat H_\varepsilon\dd s\dd z 
 =
\int_D\chi_R'(b_\varepsilon^2-1)
\partial_z\widehat H_\varepsilon\dd s\dd z
-\int_D\chi_R''
\bigl(\widehat H_\varepsilon-(1-s)\bigr)\dd s\dd z.
\end{aligned}
\end{equation}
Since $|b_\varepsilon^2-1|\le C|b_\varepsilon-1|$, one uses  \eqref{eq:cutoff52-basic-L1} and \eqref{eq:cutoff-derivatives} to conclude that 
\begin{equation}\label{eq:cutoff52-profile-first}
\left|
\int_D\chi_R'b_\varepsilon^2
\partial_z\widehat H_\varepsilon\dd s\dd z
\right|
\le
\frac{C}{\sqrt R}\sqrt{X_\varepsilon(2R)}.
\end{equation}
The uniform bounds for $\widehat H_\varepsilon,b_\varepsilon$, and
\eqref{eq:cutoff-derivatives} also give
\begin{equation}\label{eq:cutoff52-profile-second}
\left|
\int_D\chi_R''\widehat H_\varepsilon b_\varepsilon^2
\dd s\dd z
\right|
\le\frac{C}{R}.
\end{equation} 

For the cubic axial term, we write 
\begin{equation}\nonumber\label{eq:cutoff52-cubic-identity}
(\partial_z\widehat H_\varepsilon)^3
=
\partial_{zz}(\widehat H_\varepsilon^2)
\partial_z\widehat H_\varepsilon
-\partial_z\left(
\widehat H_\varepsilon
(\partial_z\widehat H_\varepsilon)^2
\right).
\end{equation}
With this identity, it follows from integration by parts in $z$ that
\begin{equation}\label{eq:cutoff52-cubic-ibp}
\begin{aligned}
 \int_D\chi_R'
\frac{(\partial_z\widehat H_\varepsilon)^3}{s}
\dd s\dd z =&~ \int_D\chi_R'
\frac{\partial_{zz}(\widehat H_\varepsilon^2)
\partial_z\widehat H_\varepsilon
-\partial_z\left(
\widehat H_\varepsilon
(\partial_z\widehat H_\varepsilon)^2
\right)}{s}
\dd s\dd z\\
=&~ \int_D 
\frac{-\chi_R'' \partial_{zz}(\widehat H_\varepsilon^2)
 \widehat H_\varepsilon- \chi_R' \partial_{zzz}(\widehat H_\varepsilon^2)
 \widehat H_\varepsilon
+ \chi_R'' 
\widehat H_\varepsilon
(\partial_z\widehat H_\varepsilon)^2 }{s}
\dd s\dd z\\
=&~
-\int_D
\frac{
\chi_R''\partial_{zz}(\widehat H_\varepsilon^2)
+\chi_R'\partial_{zzz}(\widehat H_\varepsilon^2)
}{s}
\bigl(\widehat H_\varepsilon-(1-s)\bigr)
\dd s\dd z\\
&~+
\int_D\chi_R''
\frac{\widehat H_\varepsilon
(\partial_z\widehat H_\varepsilon)^2}{s}
\dd s\dd z.
\end{aligned}
\end{equation}
In the last equality, we have used, for each fixed $s>0$, the cancellation
\begin{equation}\nonumber\label{eq:cutoff52-cubic-cancellation}
\begin{aligned}
 \int_{\mathbb R}\frac{1-s}{s}
\left[\chi_R''\partial_{zz}(\widehat H_\varepsilon^2)
+\chi_R'\partial_{zzz}(\widehat H_\varepsilon^2)\right]\dd z=\frac{1-s}{s}\int_{\mathbb R}
\partial_z\left[\chi_R'\partial_{zz}(\widehat H_\varepsilon^2)\right]\dd z=0.
\end{aligned}
\end{equation} 
Since
\[
\widehat H_\varepsilon(s,z)^2
=1-\frac{\Psi_\varepsilon(\sqrt{s},z)}{Q_\varepsilon},
\]
and the auxiliary Poiseuille stream function $\Psi_0$ is independent of $z$, one has 
\begin{equation}\label{eq:cutoff52-square-derivative-formula}
\partial_z^k(\widehat H_\varepsilon^2)(s,z)
=
-\frac{1}{2Q_\varepsilon}
\int_0^s\partial_z^ku^z(\sqrt{t},z)\dd t,
\qquad k=2,3.
\end{equation}
By \eqref{eq:cutoff52-square-derivative-formula} and
Lemma~\ref{lem:uniform_u},
\begin{equation}\label{eq:cutoff52-square-derivatives}
\left|\partial_{zz}(\widehat H_\varepsilon^2)\right|
+
\left|\partial_{zzz}(\widehat H_\varepsilon^2)\right|
\le Cs.
\end{equation}
Also, by \eqref{eq:reg-uniform-integral},
\begin{equation}\label{eq:cutoff52-square-derivatives-integral}
\begin{aligned}
\int_0^1
\frac{\widehat H_\varepsilon
(\partial_z\widehat H_\varepsilon)^2}{s}\dd s
=&~
2\int_0^1
\frac{H_\varepsilon(\partial_zH_\varepsilon)^2}{r}
\dd r
\le C.
\end{aligned}
\end{equation}

Estimating \eqref{eq:cutoff52-cubic-ibp} by
\eqref{eq:cutoff-derivatives}, \eqref{eq:cutoff52-basic-L1},
\eqref{eq:cutoff52-square-derivatives}, and
\eqref{eq:cutoff52-square-derivatives-integral}, we obtain 
\begin{equation}\label{eq:cutoff52-profile-cubic}
\left|
\int_D\chi_R'
\frac{(\partial_z\widehat H_\varepsilon)^3}{s}
\dd s\dd z
\right|
\le
\frac{C}{\sqrt R}\sqrt{X_\varepsilon(2R)}
+\frac{C}{R}.
\end{equation}

\medskip\noindent
\textbf{Step 4. The convective cutoff terms.}
Since $\int_{\mathbb R}\chi_R'\dd z=0$, we write
\begin{equation}\label{eq:cutoff52-radial-cancellation}
\begin{aligned}
\int_D\chi_R'
\frac{|\partial_r\Psi_\varepsilon|^2}{r}
\dd r\dd z = 
\int_D\chi_R'
\frac{|\partial_r\Psi_\varepsilon|^2
-16Q_\varepsilon^2r^2h^2}{r}
\dd r\dd z  .
\end{aligned}
\end{equation}
Differentiating \eqref{eq:reg-stream-square} and using
\eqref{eq:reg-b}, we obtain
\begin{equation}\nonumber\label{eq:cutoff52-stream-radial}
\partial_r\Psi_\varepsilon
=4Q_\varepsilon rH_\varepsilon b_\varepsilon(r^2,z).
\end{equation}
This, together with the uniform bounds in
Lemma~\ref{lem:reg-uniform}, gives
\begin{equation}\label{eq:cutoff52-radial-difference}
\frac{
\left|
|\partial_r\Psi_\varepsilon|^2
-16Q_\varepsilon^2r^2h^2
\right|}{r}
\le
Cr\left(
|H_\varepsilon-h|
+|b_\varepsilon(r^2,z)-1|
\right).
\end{equation}
Thus, by \eqref{eq:cutoff52-radial-cancellation},
\eqref{eq:cutoff52-radial-difference}, \eqref{eq:cutoff-derivatives},
and \eqref{eq:cutoff52-radial-L1}, we have
\begin{equation}\label{eq:cutoff52-convection-radial}
\begin{aligned}
\left|\int_D\chi_R'
\frac{|\partial_r\Psi_\varepsilon|^2}{r}\dd r\dd z\right|
&\le \int_D|\chi_R'|
\frac{\left||\partial_r\Psi_\varepsilon|^2
-16Q_\varepsilon^2r^2h^2\right|}{r}\dd r\dd z
\le \frac{C}{\sqrt R}\sqrt{X_\varepsilon(2R)}.
\end{aligned}
\end{equation}
Similarly, $|\xi_\varepsilon|+|u_\varepsilon^z|\le C$ follows from
\eqref{eq:xi-uniform} and \eqref{eq:reg-fields}. Hence, 
\begin{equation}\label{eq:cutoff52-convection-vorticity}
\left|
\int_D\chi_R'\xi_\varepsilon u_\varepsilon^z
(H_\varepsilon-h)r\dd r\dd z
\right|
\le
\frac{C}{\sqrt R}\sqrt{X_\varepsilon(2R)}.
\end{equation}

For the axial contribution, noting that $\partial_z \Psi_\varepsilon =\partial_z \Psi$, we have
\begin{equation}\label{eq:cutoff52-axial-ibp}
\begin{aligned}
 \int_D\chi_R'
\frac{|\partial_z\Psi_\varepsilon|^2}{r}\dd r\dd z 
=&~\int_D\frac{\chi_R'\partial_z\Psi}{r}\,
\partial_z\!\left[\Psi_\varepsilon-Q_\varepsilon(1-h^2)\right]
\dd r\dd z\\
=&~-\int_D
\left[\Psi_\varepsilon-Q_\varepsilon(1-h^2)\right]
\partial_z\!\left(\frac{\chi_R'\partial_z\Psi}{r}\right)
\dd r\dd z\\
=&~-\int_D
\frac{\Psi_\varepsilon-Q_\varepsilon(1-h^2)}{r}
\left(\chi_R''\partial_z\Psi+\chi_R'\partial_{zz}\Psi\right)
\dd r\dd z.
\end{aligned}
\end{equation}
Writing 
\[
\Psi_\varepsilon-Q_\varepsilon(1-h^2)
=
-Q_\varepsilon(H_\varepsilon+h)(H_\varepsilon-h),
\]
one has
\begin{equation}\label{eq:cutoff52-stream-deviation}
\left|\Psi_\varepsilon-Q_\varepsilon(1-h^2)\right|
\le C|H_\varepsilon-h|.
\end{equation}
Moreover, Lemma~\ref{lem:uniform_u} implies that 
\begin{equation}\label{eq:cutoff52-stream-axial-bounds} 
\begin{aligned}
|\partial_z\Psi(r,z)|+|\partial_{zz}\Psi(r,z)|
&\le
\int_0^r t\left(
|\partial_z u^z(t,z)|+|\partial_{zz}u^z(t,z)|
\right)\dd t 
\le Cr^2.
\end{aligned} 
\end{equation} 
Using \eqref{eq:cutoff52-stream-deviation} and
\eqref{eq:cutoff52-stream-axial-bounds} in \eqref{eq:cutoff52-axial-ibp},
and then applying \eqref{eq:cutoff-derivatives} and
\eqref{eq:cutoff52-radial-L1}, we conclude that
\begin{equation}\label{eq:cutoff52-convection-axial}
\left|
\int_D\chi_R'
\frac{|\partial_z\Psi_\varepsilon|^2}{r}\dd r\dd z
\right|
\le
\frac{C}{\sqrt R}\sqrt{X_\varepsilon(2R)}.
\end{equation}
Combining \eqref{eq:cutoff52-convection-radial},
\eqref{eq:cutoff52-convection-vorticity}, and
\eqref{eq:cutoff52-convection-axial}, and using $Q_\varepsilon\ge Q>0$,
we obtain
\begin{equation}\label{eq:cutoff52-convection}
\begin{aligned}
\left|
\frac{1}{2Q_\varepsilon}
\int_D\chi_R'
\left(
\frac{|\partial_z\Psi_\varepsilon|^2
-|\partial_r\Psi_\varepsilon|^2}{r}
-\xi_\varepsilon u_\varepsilon^z
(H_\varepsilon-h)r
\right)\dd r\dd z
\right| \le
\frac{C}{\sqrt R}\sqrt{X_\varepsilon(2R)}.
\end{aligned}
\end{equation}

\medskip\noindent
\textbf{Step 5. The remaining terms and conclusion.}
Since $\partial_zH_\varepsilon=\partial_z(H_\varepsilon-h)$,
integration by parts yields
\begin{equation}\label{eq:cutoff52-viscous-ibp}
\begin{aligned}
 &~\int_D\xi_\varepsilon
\left(
2\chi_R'\partial_zH_\varepsilon
+\chi_R''(H_\varepsilon-h)
\right)r\dd r\dd z
 =
-\int_D
\left(
2\chi_R'\partial_z\xi_\varepsilon
+\chi_R''\xi_\varepsilon
\right)(H_\varepsilon-h)r\dd r\dd z.
\end{aligned}
\end{equation}
By \eqref{eq:cutoff52-viscous-ibp}, \eqref{eq:xi-uniform},
\eqref{eq:cutoff-derivatives}, and \eqref{eq:cutoff52-radial-L1},
and using $Q_\varepsilon\ge Q>0$, we have
\begin{equation}\label{eq:cutoff52-viscous}
 \left|
\frac{1}{2Q_\varepsilon}
\int_D\xi_\varepsilon
\left(
2\chi_R'\partial_zH_\varepsilon
+\chi_R''(H_\varepsilon-h)
\right)r\dd r\dd z
\right| \le
\frac{C}{\sqrt R}\sqrt{X_\varepsilon(2R)}. 
\end{equation}
Finally, $|H_\varepsilon-h|\le1$, \eqref{eq:xi-uniform},
together with the support of $\chi_R$, imply
\begin{equation}\label{eq:cutoff52-residual}
\left|
\frac{2\varepsilon Q}{Q_\varepsilon}
\int_D\chi_Rh\,\partial_z\xi\,
(H_\varepsilon-h)r\dd r\dd z
\right|
\le C\varepsilon R.
\end{equation}

Applying \eqref{eq:reg-cutoff-controls-X} to
\eqref{eq:reg-cutoff-viscous-lower-bound}, and estimating its right-hand
side by \eqref{eq:cutoff52-profile-first},
\eqref{eq:cutoff52-profile-second},
\eqref{eq:cutoff52-profile-cubic},
\eqref{eq:cutoff52-convection},
\eqref{eq:cutoff52-viscous}, and
\eqref{eq:cutoff52-residual}, we obtain 
\[
X_\varepsilon(R)
\le
\frac{C}{\sqrt R}\sqrt{X_\varepsilon(2R)}
+\frac{C}{R}+C\varepsilon R.
\]
This proves \eqref{eq:cutoff-main} and completes the proof.
\end{proof}

We now remove the regularization by passing to the limit $\varepsilon\to 0$ in
\eqref{eq:cutoff-main}. Define
\begin{equation}\label{eq:final-H-definition}
\widehat H(s,z)
:=\sqrt{1-\frac{\Psi(\sqrt{s},z)}{Q}}
=\left(\frac{1}{2Q}
\int_s^1u^z(\sqrt{t},z)\dd t\right)^{\frac12},
\qquad (s,z)\in[0,1]\times\mathbb R.
\end{equation}
Since $u^z\ge0$ and $\Psi(1,z)=Q$, we have
\[
0\le\widehat H\le1,\qquad
\widehat H(0,z)=1,\qquad
\widehat H(1,z)=0.
\]
Set
\begin{equation}\label{eq:final-b-definition}
b(s,z):=
\begin{cases}
\displaystyle
\frac{u^z(\sqrt{s},z)}{4Q\widehat H(s,z)},
& \text{ if }\widehat H(s,z)>0,\\[8pt]
0,
& \text{ if } \widehat H(s,z)=0,
\end{cases}
\qquad (s,z)\in[0,1)\times\mathbb R,
\end{equation}
 and  define
\begin{equation}\label{eq:final-X-definition}
X(R):=\int_{-R}^R\int_0^1(b(s,z)-1)^2\dd s\dd z,
\qquad R>0.
\end{equation}

\begin{lemma}\label{lem:final-limit-profile}
The functions defined in
\eqref{eq:final-H-definition} and
\eqref{eq:final-b-definition} satisfy
\begin{equation}\label{eq:final-H-representation}
\widehat H(s,z)=\int_s^1b(t,z)\dd t,
\qquad (s,z)\in[0,1]\times\mathbb R.
\end{equation}
Moreover, there exists a constant $C>0$, independent of $R$, such that
\begin{equation}\label{eq:final-X-linear-bound}
0\le X(R)\le CR,\qquad R>0,
\end{equation}
and
\begin{equation}\label{eq:final-cutoff-limit}
X(R)\le\frac{C}{\sqrt R}\sqrt{X(2R)}+\frac{C}{R},
\qquad R\ge1.
\end{equation}
\end{lemma}

\begin{proof} 
By \eqref{eq:reg-stream-square},
\eqref{eq:reg-H-b}, and \eqref{eq:final-H-definition},
\begin{equation}\label{eq:final-Heps-square}
\widehat H_\varepsilon(s,z)^2
=\frac{\widehat H(s,z)^2+\varepsilon(1-s)^2}
{1+\varepsilon}.
\end{equation}
Since $0\le\widehat H\le1$, the inequality
$|\sqrt a-\sqrt b|^2\le|a-b|$ for $a,b\ge0$ gives
\[
|\widehat H_\varepsilon-\widehat H|^2
\le|\widehat H_\varepsilon^2-\widehat H^2|
\le\frac{\varepsilon}{1+\varepsilon}.
\]
Thus,
\begin{equation}\label{uniform-H}
 \widehat H_\varepsilon\to\widehat H \text{ uniformly on }
 [0,1]\times\mathbb R.
\end{equation}

Differentiating \eqref{eq:final-Heps-square} in $s$,
and using \eqref{eq:final-H-definition},
\eqref{eq:reg-b}, and $Q_\varepsilon=(1+\varepsilon)Q$,
we obtain
\begin{equation}\label{eq:final-beps-explicit}
b_\varepsilon(s,z)
=\frac{u^z(\sqrt{s},z)+4\varepsilon Q(1-s)}
{4Q_\varepsilon\widehat H_\varepsilon(s,z)},
\qquad 0\le s<1.
\end{equation}
Fix $(s,z)\in[0,1)\times\mathbb R$.
If $\widehat H(s,z)>0$, the uniform convergence of $\widehat H_\varepsilon$ and \eqref{eq:final-beps-explicit} imply
\[
b_\varepsilon(s,z)\longrightarrow
\frac{u^z(\sqrt{s},z)}{4Q\widehat H(s,z)}
=b(s,z).
\]
If $\widehat H(s,z)=0$, then
\eqref{eq:final-H-definition} gives
\[
\int_s^1u^z(\sqrt{t},z)\dd t=0.
\]
The continuity and nonnegativity of $u^z$ imply
$u^z(\sqrt{t},z)=0$ for every $t\in[s,1]$.
Hence \eqref{eq:final-Heps-square} and
\eqref{eq:final-beps-explicit} yield, at this fixed point,
\[
\widehat H_\varepsilon(s,z)
=\sqrt{\frac{\varepsilon}{1+\varepsilon}}(1-s),
\qquad
b_\varepsilon(s,z)
=\sqrt{\frac{\varepsilon}{1+\varepsilon}}
\longrightarrow0=b(s,z).
\]
Consequently,
\begin{equation}\label{eq:final-b-pointwise}
b_\varepsilon(s,z)\longrightarrow b(s,z)
\qquad\text{for every }(s,z)\in[0,1)\times\mathbb R.
\end{equation}
Passing to the limit in \eqref{eq:reg-uniform-first} gives
\begin{equation}\nonumber\label{eq:final-b-bound}
0\le b(s,z)\le C, 
\end{equation}
where $C$ is independent of $s$ and $z$. This uniform bound implies 
\[
0\le X(R)\le2R(C+1)^2,
\]
which proves \eqref{eq:final-X-linear-bound}. 

By \eqref{eq:reg-b} and
$\widehat H_\varepsilon(1,z)=0$, we have 
\[
\widehat H_\varepsilon(s,z)
=\int_s^1b_\varepsilon(t,z)\dd t.
\]
For each fixed $z$, with the convergence \eqref{uniform-H},
\eqref{eq:final-b-pointwise} and the uniform bound
\eqref{eq:reg-uniform-first}, one may apply the
dominated convergence theorem to obtain
\[
\widehat H(s,z)=\int_s^1b(t,z)\dd t
\qquad\text{for every }s\in[0,1].
\]
This proves \eqref{eq:final-H-representation}.

Furthermore, for every fixed $R>0$, \eqref{eq:final-b-pointwise} and
\eqref{eq:reg-uniform-first} imply, by the dominated convergence theorem, that 
\begin{equation}\label{eq:final-X-convergence}
X_\varepsilon(R)
=\int_{-R}^R\int_0^1(b_\varepsilon-1)^2\dd s\dd z
\longrightarrow
\int_{-R}^R\int_0^1(b-1)^2\dd s\dd z
=X(R).
\end{equation}
Then we pass to the limit $\varepsilon\to 0$ in
\eqref{eq:cutoff-main}, and arrive at \eqref{eq:final-cutoff-limit}.
This completes the proof.
\end{proof}
 
Now we are ready to prove Theorem~\ref{thm:main}.
\begin{proof}[Proof of Theorem~\ref{thm:main}]
The zero-flux case has already been settled, so assume $Q>0$.
Let $X$ be defined by \eqref{eq:final-X-definition}.
Since its integrand is nonnegative, $X$ is nondecreasing. 
Substituting the linear bound \eqref{eq:final-X-linear-bound} into
\eqref{eq:final-cutoff-limit}, we obtain
\[
X(R)\le C\sqrt{2C}+\frac CR\le C_1,
\qquad R\ge1,
\]
where $C_1$ is independent of $R$.
Applying this uniform bound to $X(2R)$ in
\eqref{eq:final-cutoff-limit} gives
\[
X(R)\le\frac{C\sqrt{C_1}}{\sqrt R}+\frac CR,
\qquad R\ge1.
\]
For any fixed $R_0\ge1$, the monotonicity of $X$ therefore yields
\[
0\le X(R_0)\le X(R)
\le\frac{C\sqrt{C_1}}{\sqrt R}+\frac CR,
\qquad R\ge R_0.
\]
Letting $R\to\infty$, we conclude that $X(R_0)=0$.
Since $R_0\ge1$ is arbitrary, $X(R)=0$ for every $R\ge1$.
It follows that
\[
b(s,z)=1
\qquad\text{for almost every }(s,z)\in(0,1)\times\mathbb R.
\]
By Fubini's theorem and
\eqref{eq:final-H-representation},
\[
\widehat H(s,z)=\int_s^1b(t,z)\dd t=1-s
\]
for every $s\in[0,1]$ and almost every $z\in\mathbb R$.
Since $\widehat H$ is continuous by
\eqref{eq:final-H-definition}, this identity holds
throughout $[0,1]\times\mathbb R$. Now, it follows from the same argument in the proof of Proposition \ref{prop:periodic-rigidity} that the corresponding velocity field $u$ and the pressure $p$ are given by 
\begin{equation}\nonumber
u(r,z)=4Q(1-r^2)e_z,\qquad p(r,z)=-16Qz+p_0.
\end{equation}
This completes the proof of Theorem \ref{thm:main}.
\end{proof}

\medskip

{\bf Acknowledgement.} The research of Wang is partially supported by NSFC Grant 12671279, and the Natural Science Foundation of Jiangsu Province (Grant~BK20240147).
The research of Xie is partially supported by NSFC Grants 12571238 and 12426203.

\end{document}